\documentclass{article}
\usepackage{lineno}
\usepackage[margin=1in,top=3cm, bottom=3cm]{geometry}
\usepackage[utf8]{inputenc}
\usepackage{float}
\usepackage{subcaption}
\usepackage{amsmath,amsfonts,amssymb,amsthm,bbm,mathrsfs}
\usepackage{tikz}
\usepackage{subcaption}
\usetikzlibrary{arrows.meta, positioning, calc}
\usepackage[shortlabels]{enumitem}
\usepackage{xcolor}
\usepackage{graphicx}      % Include external images (PDF, PNG, JPG)
\usepackage{tikz}          % Create drawings directly in LaTeX
\usepackage{pgfplots}      % Plot mathematical functions and data
\pgfplotsset{compat=1.18}
\usepackage{subcaption}    % Subfigures
\usepackage{float}         % Precise figure placement
\usepackage{tikz}
\usepackage{float}
\usetikzlibrary{calc}
\usepackage{amsthm}

\usepackage{comment}
\usepackage{appendix}
\usepackage{setspace}
\usepackage{fancyhdr}
\usepackage[]{hyperref}
\hypersetup{
    colorlinks=true,
    linkcolor=black,
    filecolor=magenta,
    urlcolor=black,
    citecolor=black,
    pdfpagemode=FullScreen
}

\newtheorem{thm}{Theorem}[section]
\newtheorem{df}{Definition}[section]

\newtheorem{prop}{Proposition}[section]
\newtheorem{lm}{Lemma}[section]
\newtheorem{cor}{Corollary}[section]
\numberwithin{equation}{section}

\fancypagestyle{firstpage}{
\fancyhf{} % clear headers and footers

\fancyfoot[L]{%
\footnotesize
\rule{5cm}{0.6pt}\\
$^\dagger$ LR Analysis and Control of PDEs, LR 22ES03, Department of Mathematics, Faculty of Sciences of
Monastir, University of Monastir, Tunisia.  E-mail address: \textcolor{blue}{\texttt{kais.ammari@fsm.rnu.tn}}\\
$^\ddagger$ Dipartimento di Matematica, Università degli Studi di Salerno,  Via Giovanni Paolo II, 132, 84084 Fisciano (SA), Italy.  E-mail addresses: \textcolor{blue}{\texttt{abdoelgrou@gmail.com}}, \textcolor{blue}{\texttt{aelgrou@unisa.it}}; \textcolor{blue}{\texttt{arhandi@unisa.it}}
}
}

\title{Control of Hybrid Heat Dynamics on Metric Graphs with Localized Stochastic Perturbations}

\author{Kaïs Ammari$^\dag$,\,\,\,Abdellatif Elgrou$^\ddag$\;\,and\; Abdelaziz Rhandi$^\ddag$}

\begin{document}

%Title and Author Information
\maketitle
\vspace{-2em}

\vspace{1em}
\thispagestyle{firstpage}

\begin{abstract}
In this paper, we study the controllability of a hybrid heat equation on a finite connected metric tree, where stochastic perturbations act on a prescribed subset of edges, while the remaining edges evolve without direct stochastic forcing and may have random coefficients. The dynamics on different edges are coupled through continuity and Kirchhoff transmission conditions at interior vertices, together with Dirichlet or Neumann boundary conditions at exterior vertices. We consider distributed controls supported on a measurable space--time region \(E_T\times\omega\), where the sets \(E_T\) and \(\omega\) satisfy suitable geometric conditions. By exploiting the spectral properties of the associated mixed Kirchhoff Laplacian and an appropriate spectral inequality, we establish an interpolation inequality for the adjoint system. This inequality is then employed in a Lebeau--Robbiano telescoping argument to derive the desired observability estimate. Finally, the null and approximate controllability of the system are established via the Hilbert Uniqueness Method (HUM).
\end{abstract}

\vspace{1em}

% ================================================================
% SECTION 1
% ================================================================

\section{Introduction}\label{sec:problem}

Controllability problems for diffusion equations on networks have received considerable attention, motivated by applications in transport systems, biological networks, communication infrastructures, energy distribution, and engineering. Metric graphs provide a natural framework for modeling such systems, with edges representing one-dimensional media and vertices describing their interactions through suitable transmission conditions. Compared with classical parabolic equations on Euclidean domains, the network geometry introduces additional challenges in the analysis of observability and controllability. Various controllability, observability, and stability results for parabolic and hyperbolic equations on networks and quantum graphs have been established; see, for instance, \cite{grapcontr2,ApraizBarcenaPetisco2023,BarcenaPetiscoCav,EgidiEtAl,Iwasaki}, as well as the monographs \cite{grapcontr5,dagerZuauzua}. In a related context, we also refer to \cite{aroraFijMugrhan} for the study of Ornstein--Uhlenbeck semigroups on rooted trees and to \cite{Mugnorhandi} for related results on star graphs.

In many applications, random perturbations may affect only selected components of a network, while the remaining components evolve without direct stochastic forcing. This situation can arise in thermal systems, where some branches are exposed to environmental disturbances or fluctuations in operating conditions, whereas others operate under comparatively stable conditions.  Such configurations motivate the study of hybrid diffusion models with localized stochastic forcing, in which heat equations subject to different stochastic influences evolve on the edges of a network and are coupled through transmission conditions at the vertices. Such networks, which may represent systems of interconnected pipes, are naturally described by metric graphs, with edges representing pipes and vertices representing their junctions.

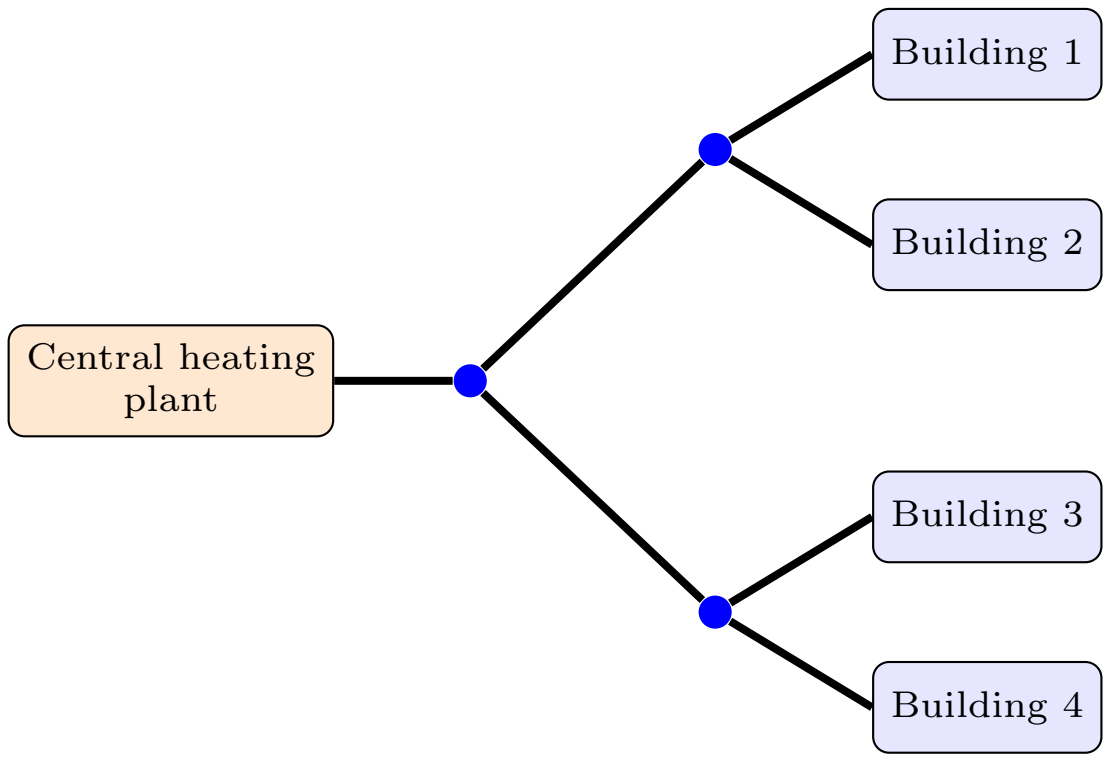
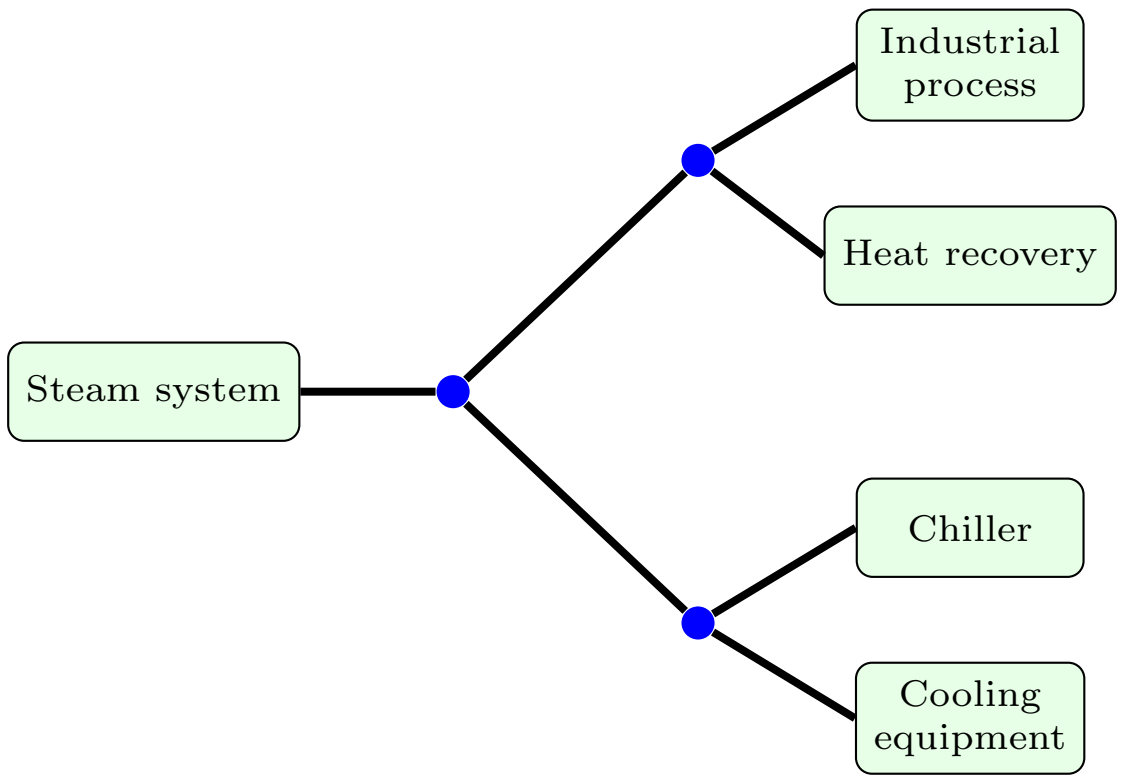
\begin{figure}[htbp]
\centering

%========================================
% (a) District heating network
%========================================
\begin{subfigure}[b]{0.48\textwidth}
\centering
\begin{tikzpicture}[
    x=0.9cm,y=0.9cm,
    vertex/.style={
        circle,fill=blue,inner sep=2.2pt
    },
    plant/.style={
        draw,rounded corners=3pt,
        fill=orange!18,
        minimum width=1.5cm,
        minimum height=0.7cm,
        font=\scriptsize,align=center
    },
    building/.style={
        draw,rounded corners=3pt,
        fill=blue!10,
        minimum width=1.3cm,
        minimum height=0.6cm,
        font=\scriptsize,align=center
    },
    pipe/.style={line width=1.5pt}
]

% Central source
\node[plant] (P) at (0,0)
    {Central heating\\plant};

% Main junction
\node[vertex] (J1) at (2.2,0) {};

% Secondary junctions
\node[vertex] (J2) at (4,1.7) {};
\node[vertex] (J3) at (4,-1.7) {};

% Consumers
\node[building] (B1) at (6,2.4) {Building 1};
\node[building] (B2) at (6,1.0) {Building 2};
\node[building] (B3) at (6,-1.0) {Building 3};
\node[building] (B4) at (6,-2.4) {Building 4};

% Pipeline connections
\draw[pipe] (P.east)--(J1);
\draw[pipe] (J1)--(J2);
\draw[pipe] (J1)--(J3);

\draw[pipe] (J2)--(B1.west);
\draw[pipe] (J2)--(B2.west);
\draw[pipe] (J3)--(B3.west);
\draw[pipe] (J3)--(B4.west);

\end{tikzpicture}

\caption{District heating network.}
\label{fig:district-heating}
\end{subfigure}
\hfill
%========================================
% (b) Industrial thermal system
%========================================
\begin{subfigure}[b]{0.48\textwidth}
\centering
\begin{tikzpicture}[
    x=0.9cm,y=0.9cm,
    vertex/.style={
        circle,fill=blue,inner sep=2.2pt
    },
    component/.style={
        draw,rounded corners=3pt,
        fill=green!10,
        minimum width=1.5cm,
        minimum height=0.65cm,
        font=\scriptsize,align=center
    },
    pipe/.style={line width=1.5pt}
]

% Steam system
\node[component] (S) at (0,0)
    {Steam system};

% Junctions
\node[vertex] (J1) at (2.2,0) {};
\node[vertex] (J2) at (4,1.7) {};
\node[vertex] (J3) at (4,-1.7) {};

% Industrial components
\node[component] (I) at (6,2.4)
    {Industrial\\process};

\node[component] (H) at (6,1.0)
    {Heat recovery};

\node[component] (C1) at (6,-1.0)
    {Chiller};

\node[component] (C2) at (6,-2.4)
    {Cooling\\equipment};

% Thermal connections
\draw[pipe] (S.east)--(J1);
\draw[pipe] (J1)--(J2);
\draw[pipe] (J1)--(J3);

\draw[pipe] (J2)--(I.west);
\draw[pipe] (J2)--(H.west);
\draw[pipe] (J3)--(C1.west);
\draw[pipe] (J3)--(C2.west);

\end{tikzpicture}

\caption{Industrial thermal system.}
\label{fig:industrial-thermal}
\end{subfigure}

\caption{Schematic illustrations of thermal networks motivating the study.}
\label{fig:thermal-applications}
\end{figure}

Two relevant examples are \textit{district heating networks} and \textit{industrial thermal systems}. Related applications can also be found in gas transportation networks, where transient gas-flow dynamics have been studied; see, for instance, \cite{hanherleusc} and the references therein. In district heating networks, thermal energy is generated centrally and distributed to buildings through interconnected pipelines carrying hot water. These networks consist of interconnected pipes and junctions, where temperature, pressure, and mass flow rates are key variables. Their design and analysis have been investigated in \cite{ancbinabramel,MazharLiushuk}, highlighting the importance of thermal and hydraulic processes. Another relevant example is provided by industrial thermal systems, which involve heat recovery and containment, steam systems, and chillers. In this context, \cite{kappcho22} analyzed industrial energy audits and identified measures to improve thermal-system efficiency and reduce energy consumption and emissions. Illustrations of these two applications are presented in Figure~\ref{fig:thermal-applications}.

In both district heating networks and industrial thermal systems, disturbances affecting selected components may influence the overall thermal behavior through interactions across the network. Such disturbances may arise from environmental conditions, fluctuations in operating regimes, or uncertainties in thermal parameters, and need not be uniformly distributed throughout the system. In our mathematical framework, these interactions are represented by transmission conditions at the vertices, expressing temperature continuity and conservation of heat flux. This motivates the study of hybrid heat equations on metric graphs, in which different edges may be subject to different stochastic influences while remaining coupled through the network structure. From an application viewpoint, the controllability of such systems is particularly relevant to the regulation of thermal networks in the presence of uncertainties and external disturbances. In particular, when control actions are available only within a prescribed region, the null controllability problem addresses whether suitable distributed controls can compensate for the effects of these disturbances and drive the temperature deviation from a reference equilibrium to zero at a prescribed final time.

In this work, we investigate the controllability of such systems on finite connected metric trees. We consider Brownian perturbations acting on a prescribed subset of edges, while the remaining edges evolve without direct stochastic forcing. The dynamics are coupled through continuity and Kirchhoff conditions at interior vertices, together with suitable boundary conditions at exterior vertices. Our aim is to determine whether a distributed control, supported on a prescribed space--time region, can drive the system to a desired final state, namely, the zero-temperature state, or steer it arbitrarily close to a prescribed target state, despite the presence of localized stochastic perturbations.

Stochastic controllability of parabolic equations has been studied using some approaches, including Carleman estimates, duality methods, and spectral techniques; see, for example, \cite{contrStchRobin,barelboman,lu2011some,lu2021mathematical,tang2009null}. In particular, spectral inequalities for low-frequency subspaces have played an important role in establishing observability estimates and controllability results for a class of stochastic heat equations; see \cite{grapcontr3,liuyum26sicon,lu2011some,yanduzh}.

In this paper, we establish the \emph{null controllability} and
\emph{approximate controllability} of a hybrid stochastic--deterministic
heat system on a finite metric tree, whose deterministic part may also
involve random coefficients.  The edges are divided into two classes: on a prescribed subset, the dynamics are governed by a stochastic heat equation driven by Brownian motion, whereas on the remaining edges there is no direct stochastic forcing. The two components are coupled through continuity and Kirchhoff transmission conditions at the interior vertices, together with prescribed Dirichlet or Neumann conditions at the exterior vertices. The control is distributed in space and time and supported in a measurable set $E_T\times\omega$, where $E_T\subset(0,T)$ has positive Lebesgue measure and $\omega\subset G$ satisfies a suitable $(\gamma,\rho)$-sampling condition. Our main result establishes that, for every admissible initial state, one can find an admissible control such that the corresponding solution vanishes at the final time \(T\) or can be steered arbitrarily
close to a prescribed target temperature.

The main analytical difficulty lies in the interaction between the network geometry, the localized stochastic dynamics, and the measurable control region. Although stochastic perturbations act only on a subset of edges, the transmission conditions couple these edges to the remaining components at the interior vertices. Consequently, the system cannot be treated as a collection of independent stochastic and deterministic equations. Instead,  well-posedness, controllability and observability must be established for the coupled system on the entire metric graph.

We briefly review some related works relevant to the main topics of this paper:
\begin{itemize}
\item \textit{Controllability of parabolic equations on networks.}
Controllability and observability for heat equations on metric graphs with Kirchhoff transmission conditions have been investigated using, among other tools, Carleman estimates; see \cite{ApraizBarcenaPetisco2023}. More recently, the Graph Geometric Control Condition (GGCC) has been introduced in \cite{grapcontr2} as a geometric framework for studying controllability on metric graphs and has been shown to provide, in particular, sufficient conditions for the null controllability of the heat equation on metric graphs. The same reference, \cite{grapcontr2}, also presents a detailed analysis of controllability for wave and Schrödinger equations on metric graphs. These results highlight the important role of network geometry and the location of the control region.

\item\textit{Stochastic controllability of parabolic equations.}
Controllability of stochastic parabolic equations involving either reaction terms alone or both reaction and advection terms have been studied using Carleman estimates and duality arguments; see, for instance, \cite{contrStchRobin,barelboman,tang2009null} and the monograph \cite{lu2021mathematical}. An alternative approach is based on spectral methods, first introduced by Lebeau and Robbiano in \cite{LbeaRobia} to study the controllability of the classical heat equation. These methods combine a spectral inequality for low-frequency components with quantitative decay estimates for high-frequency modes under the heat semigroup. They have also been successfully extended to a class of stochastic heat equations involving a single localized control acting in the drift; see \cite{lu2011some}. More generally, spectral inequalities have been employed to establish observability estimates and, consequently, controllability results for certain classes of stochastic evolution equations; see \cite{liuyum26sicon}.

\item\textit{Spectral inequalities on metric graphs.}
A key ingredient in our analysis is a quantitative spectral inequality for low-frequency spectral subspaces observed on a measurable sampling set. Such inequalities are closely related to Logvinenko--Sereda-type uncertainty principles \cite{Kovrijkine1,Kovrijkine2,Logsera74} and play a central role in the Lebeau--Robbiano method; see, for example, \cite{EgidiSeelmann,EgidiVeselic,Egidi}. The spectral theory of Laplacians on metric and quantum graphs, including self-adjoint realizations with Kirchhoff conditions, is developed in \cite{berkokoch,Kurasov,Mugnolo,Post}. In particular, Logvinenko--Sereda-type spectral inequalities for
one-dimensional vector-valued self-adjoint operators on metric graphs
and suitably distributed measurable sets were established in
\cite{EgidiEtAl}. Building on this spectral estimate, our approach
combines it with a stochastic adjoint framework to achieve our
controllability results.
\end{itemize}

Once we establish the well-posedness of the controlled forward system and its adjoint backward system, we exploit the spectral decomposition of the mixed Dirichlet--Neumann Kirchhoff Laplacian to separate the adjoint solution into its low- and high-frequency components. The spectral inequality controls the low-frequency components on the sampling set, while the parabolic decay of the high-frequency component provides a complementary estimate. A Lebeau--Robbiano iteration then yields the required observability estimate on the measurable time set $E_T$. Finally, a duality argument gives the null and approximate controllability of our hybrid heat system.

The main contribution of this work is to establish the  controllability of a hybrid heat equation on finite metric trees, subject to localized stochastic effects, mixed Dirichlet--Neumann boundary conditions, and continuity and Kirchhoff transmission conditions, with controls supported on measurable subsets of the space--time domain. To the best of our knowledge, the interplay between localized stochastic forcing, metric-tree geometry, and measurable space--time control regions has not previously been investigated in this setting. Our results demonstrate that the spectral approach underlying the Lebeau--Robbiano method can be extended to this hybrid framework, yielding a quantitative observability estimate and, consequently, null and approximate controllability.

The paper is organized as follows. In the next subsection, we formulate
the problem under consideration. In Section~\ref{sec2}, we introduce
the basic notions and function spaces associated with finite metric
trees and define the mixed Dirichlet--Neumann Kirchhoff Laplacian. We
also establish the well-posedness of \eqref{eq:state-system} and its
adjoint system. In Section~\ref{sec4}, we introduce the notion of a
sampling set and combine the spectral inequality for the mixed
Kirchhoff Laplacian with the Lebeau--Robbiano method to derive an
interpolation inequality and the corresponding observability estimate
for the adjoint system. Finally, in Section~\ref{sec5}, we apply the
Hilbert Uniqueness Method to establish our distributed controllability results of \eqref{eq:state-system}. In Section~\ref{secc55}, we conclude the paper by presenting some
perspectives for future research.

%================================================================
% SUBSECTION: STATEMENT OF THE PROBLEM
% ================================================================

% ================================================================
% SECTION: STATEMENT OF THE PROBLEM  (Section 1)
% ================================================================

\subsection{Statement of the Problem}

Let $G=(V,E)$ be a finite, connected metric tree whose edge set is given by
\[
E=\{e_1,\ldots,e_N\},
\]
where $N\in\mathbb{N}$ denotes the number of edges. Each edge $e\in E$ is identified with an open interval
\[
I_e=(0,\ell_e),\qquad \ell_e>0,
\]
where $\ell_e>0$ is the length of the edge $e$. The vertex set $V$ is decomposed into interior and exterior vertices,
\[
V=V_{\mathrm{int}}\cup V_{\mathrm{ext}},
\qquad
V_{\mathrm{int}}\cap V_{\mathrm{ext}}=\varnothing.
\]
For each vertex $v\in V$, we denote by $\deg(v)$ the degree of $v$, that is,
the number of edges incident to $v$. We then define
\[
V_{\mathrm{int}}
=
\{v\in V:\deg(v)\geq 2\}
\]
as the set of interior vertices, and
\[
V_{\mathrm{ext}}
=
\{v\in V:\deg(v)=1\}
\]
as the set of exterior (boundary) vertices. Thus, an interior vertex is a vertex incident to at least two edges, whereas an exterior vertex is a leaf of the metric tree, incident to exactly one edge.

\begin{figure}[H]
    \centering
    \begin{tikzpicture}[
        vertex/.style={circle, fill=black, inner sep=2.2pt},
        intvertex/.style={circle, fill=blue, inner sep=3pt},
        extvertex/.style={circle, fill=red, inner sep=3pt},
        edge/.style={line width=2pt},
        label/.style={font=\small},
        every node/.style={font=\small}
    ] 

    % Vertices
    \node[intvertex, label=above:$v_1$] (v1) at (0,2) {};
    \node[intvertex, label=below:$v_2$] (v2) at (3,0) {};
    \node[intvertex, label=above:$v_3$] (v3) at (6,2) {};

    \node[extvertex, label=left:$v_4$]  (v4) at (-2,4) {};
    \node[extvertex, label=left:$v_5$]  (v5) at (-2,0) {};
    \node[extvertex, label=below:$v_6$] (v6) at (3,-2) {};
    \node[extvertex, label=right:$v_7$] (v7) at (8,0) {};
    \node[extvertex, label=right:$v_8$] (v8) at (8,4) {};

    % Edges
    \draw[edge] (v4) -- node[label, above right] {$e_1$} (v1);
    \draw[edge] (v5) -- node[label, below right] {$e_2$} (v1);
    \draw[edge] (v1) -- node[label, above] {$e_3$} (v2);
    \draw[edge] (v2) -- node[label, below left] {$e_4$} (v6);
    \draw[edge] (v2) -- node[label, above] {$e_5$} (v3);
    \draw[edge] (v3) -- node[label, below left] {$e_6$} (v7);
    \draw[edge] (v3) -- node[label, above left] {$e_7$} (v8);

    % Degree labels
    \node[label, blue!70!black] at (0.15,2.45) {$v_1$};
    \node[label, blue!70!black] at (3.25,0.45) {$v_2$};
    \node[label, blue!70!black] at (6.15,2.45) {$v_3$};

    \node[label, red!70!black] at (-2.4,4.25) {$v_4$};
    \node[label, red!70!black] at (-2.4,-0.35) {$v_5$};
    \node[label, red!70!black] at (3,-2.45) {$v_6$};
    \node[label, red!70!black] at (8.4,-0.35) {$v_7$};
    \node[label, red!70!black] at (8.4,4.25) {$v_8$};

    % Legend
    \node[intvertex] at (1.0,-3.5) {};
    \node[label, right] at (1.15,-3.5) {interior vertex};

    \node[extvertex] at (4.3,-3.5) {};
    \node[label, right] at (4.45,-3.5) {exterior vertex};
% Degree information below the graph
\node[font=\small] at (0,-3.0)
    {$\deg(v_1)=3$};

\node[font=\small] at (3,-3.0)
    {$\deg(v_2)=3$};

\node[font=\small] at (6,-3.0)
    {$\deg(v_3)=3$};

\node[font=\small] at (9,-3.0)
    {$\deg(v_{4,5,6,7,8})=1$};
    \end{tikzpicture}
   \caption{Schematic representation of a finite connected metric tree
consisting of seven edges $(e_i)_{i=1}^{7}$, three interior vertices
$(v_i)_{i=1}^{3}$, and five exterior vertices $(v_i)_{i=4}^{8}$.}
    \label{fig:metric-tree-vertices}
\end{figure}
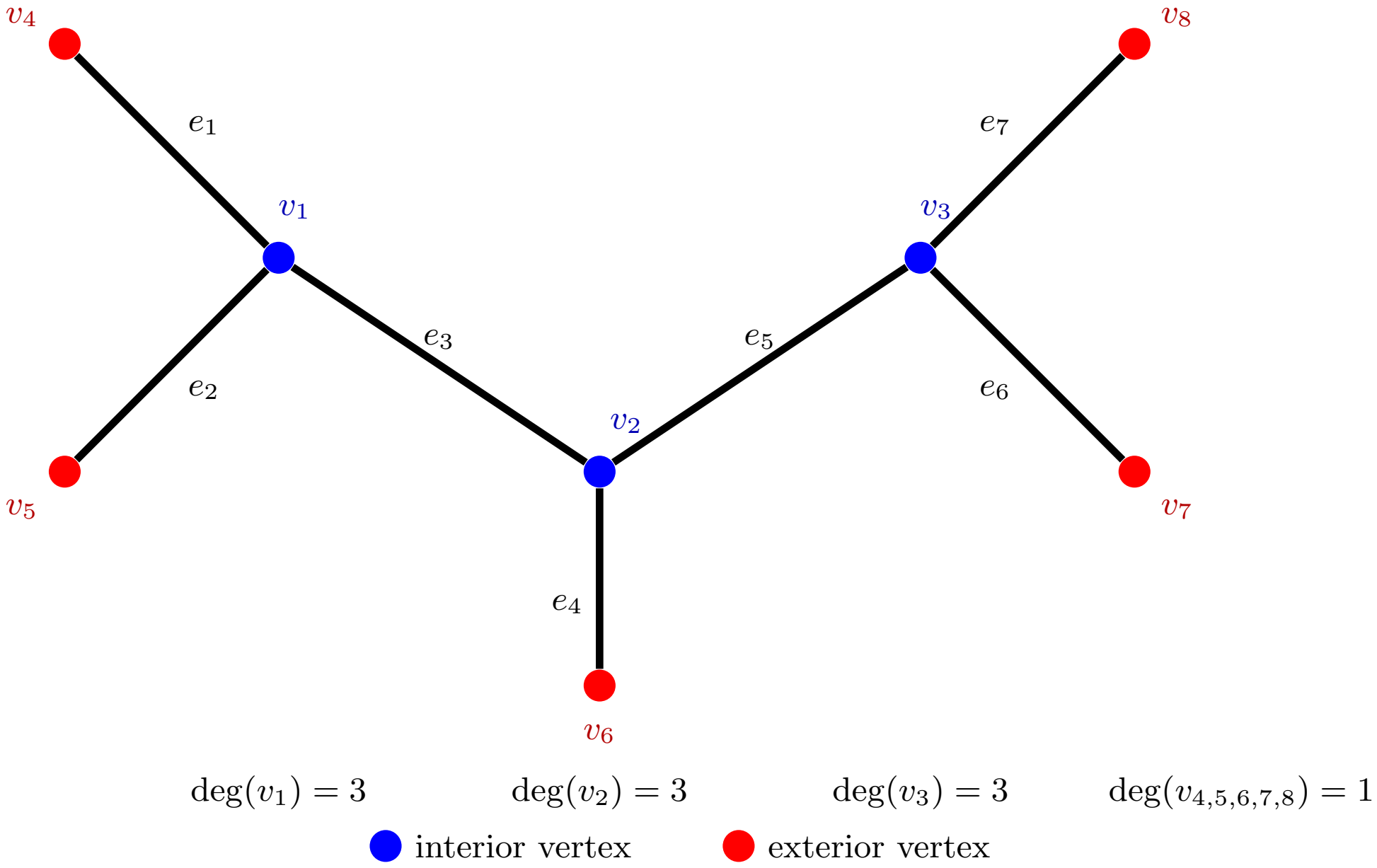

For every vertex $v\in V$, we denote by
\[
E_v=\{e\in E:\ v\in\overline{e}\}
\]
the set of edges incident to $v$. For example, as illustrated in Figure~\ref{fig:metric-tree-vertices}, we have $E_{v_1}=\{e_1,e_2,e_3\}$.

Let $(\Omega,\mathcal F,\{\mathcal F_t\}_{t\geq0},\mathbb P)$ be a fixed
complete filtered probability space satisfying the usual conditions. Let
$\mathcal X$ be a Banach space. We denote by $C([0,T];\mathcal X)$ the
Banach space of all continuous $\mathcal X$-valued functions $\varphi$ on
$[0,T]$, endowed with the norm
\[
\|\varphi\|_{C([0,T];\mathcal X)}
:=
\max_{0\leq t\leq T}\|\varphi(t)\|_{\mathcal X}.
\]
For a sub-$\sigma$-algebra $\mathcal G\subset\mathcal F$, we denote by
$L^2_{\mathcal G}(\Omega;\mathcal X)$ the space of $\mathcal X$-valued, $\mathcal G$-measurable random variables $X$ such that
$\mathbb E\|X\|_{\mathcal X}^2<\infty$, equipped with the norm
\[
\|X\|_{L^2_{\mathcal G}(\Omega;\mathcal X)}
:=
\left(\mathbb E\|X\|_{\mathcal X}^2\right)^{1/2}.
\]
We denote by $L^2_{\mathcal F}(0,T;\mathcal X)$ the space of all
progressively measurable, $\mathcal X$-valued stochastic processes
$X=\{X(t)\}_{t\in[0,T]}$ satisfying
$\mathbb E\int_0^T\|X(t)\|_{\mathcal X}^2\,dt<\infty$, equipped with the norm
\[
\|X\|_{L^2_{\mathcal F}(0,T;\mathcal X)}
:=
\left(
\mathbb E\int_0^T\|X(t)\|_{\mathcal X}^2\,dt
\right)^{1/2}.
\]
Similarly, we denote by $L^\infty_{\mathcal F}(0,T;\mathcal X)$ the space of
all progressively measurable, $\mathcal X$-valued processes
$X=\{X(t)\}_{t\in[0,T]}$ such that
\[
\operatorname*{ess\,sup}_{(t,\xi)\in(0,T)\times\Omega}
\|X(t,\xi)\|_{\mathcal X}<\infty,
\]
equipped with the norm
\[
\|X\|_{L^\infty_{\mathcal F}(0,T;\mathcal X)}
:=
\operatorname*{ess\,sup}_{(t,\xi)\in(0,T)\times\Omega}
\|X(t,\xi)\|_{\mathcal X}.
\]
(Here, $\xi\in\Omega$ denotes a generic sample point in the probability space $(\Omega,\mathcal{F},\mathbb{P})$. This notation is adopted to avoid confusion with the spatial sampling control set $\omega\subset G$, which will be introduced below).  In the case $\mathcal X=\mathbb R$, we simply write $L^\infty_{\mathcal F}(0,T)$ in place of $L^\infty_{\mathcal F}(0,T;\mathbb{R})$. Moreover, we denote by $L^2_{\mathcal F}(\Omega;C([0,T];\mathcal X))$
the space of all adapted continuous $\mathcal X$-valued processes
$X=\{X(t)\}_{t\in[0,T]}$ satisfying
$$\mathbb E\left[\max_{0\leq t\leq T}\|X(t)\|_{\mathcal X}^2\right]<\infty,$$
with the norm
\[
\|X\|_{L^2_{\mathcal F}(\Omega;C([0,T];\mathcal X))}
:=
\left(
\mathbb E\left[
\max_{0\leq t\leq T}\|X(t)\|_{\mathcal X}^2
\right]
\right)^{1/2}.
\]

In the sequel, the edge set is further decomposed as
\[
E=E_{\mathrm{sto}}\cup E_{\mathrm{det}},
\qquad
E_{\mathrm{sto}}\cap E_{\mathrm{det}}=\varnothing,
\]
where $E_{\mathrm{sto}}$ denotes the set of edges subject to direct stochastic forcing, which we model by means of independent Brownian motions, whereas $E_{\mathrm{det}}$ consists of the edges without direct stochastic forcing.

We now specify the stochastic perturbations acting on the metric tree \(G\).
The edges belonging to \(E_{\mathrm{sto}}\) are subject to stochastic
perturbations, whereas the edges in \(E_{\mathrm{det}}\) evolve without
direct stochastic forcing. For each edge \(e\in E_{\mathrm{sto}}\), let
\(W_e=\{W_e(t)\}_{t\geq 0}\) be a one-dimensional standard Brownian
motion defined on the filtered probability space
\(
(\Omega,\mathcal F,\{\mathcal F_t\}_{t\geq 0},\mathbb P).
\)
We assume that the family
\(\{W_e\}_{e\in E_{\mathrm{sto}}}\) consists of independent
one-dimensional standard Brownian motions. Equivalently, this family
forms a multidimensional standard Brownian motion. Throughout the
paper, the filtration \(\{\mathcal F_t\}_{t\geq 0}\) is taken to be the
natural filtration generated by this family
\(\{W_e\}_{e\in E_{\mathrm{sto}}}\), augmented by all
\(\mathbb P\)-null sets. In particular, it satisfies the usual
conditions: it is complete and right-continuous. All stochastic processes considered throughout the paper are defined
with respect to this fixed filtration.  In particular, for every
\(e\in E_{\mathrm{sto}}\), we have
\[
W_e(0)=0,
\qquad
W_e(t)-W_e(s)\sim\mathcal N(0,t-s),
\quad 0\leq s<t,
\]
and the increment \(W_e(t)-W_e(s)\) is independent of
\(\mathcal F_s\). Moreover, the quadratic covariations of these
Brownian motions satisfy
\[
d[W_e,W_{e'}]_t
=\delta_{ee'}\,dt,
\qquad e,e'\in E_{\mathrm{sto}},
\]
where \(\delta_{ee'}\) denotes the Kronecker delta.

\begin{figure}[H]
    \centering
    \begin{tikzpicture}[
        intvertex/.style={
            circle, fill=blue, inner sep=3pt
        },
        extvertex/.style={
            circle, fill=red, inner sep=3pt
        },
        stochastic/.style={
            line width=2pt, blue!65!black
        },
        deterministic/.style={
            line width=2pt, black
        },
        control/.style={
            line width=2pt, red
        },
        label/.style={font=\small},
        every node/.style={font=\small}
    ]

    % Interior vertices (blue)
      \node[intvertex, label=above:$v_1$] (v1) at (3,0) {};
    \node[intvertex, label=below:$v_3$] (v3) at (6,-1.8) {};

    % Exterior vertices (red)
    \node[extvertex, label=above:$v_2$] (v2) at (6,1.3) {};
     \node[extvertex, label=above:$v_0$] (v0) at (0,0) {};
    \node[extvertex, label=right:$v_4$] (v4) at (9,-3) {};
    \node[extvertex, label=right:$v_5$] (v5) at (9,-0.6) {};

    % Edges
    \draw[deterministic]
        (v0) -- node[label, below] {$e_1$} (v1);

    \draw[stochastic]
        (v1) -- node[label, above] {$e_2$} (v2);

    \draw[deterministic]
        (v1) -- node[label, below] {$e_3$} (v3);

    \draw[stochastic]
        (v3) -- node[label, below left] {$e_4$} (v4);

    \draw[deterministic]
        (v3) -- node[label, above left] {$e_5$} (v5);

    % Distributed control sampling set omega
    % Short red segments regularly distributed along each edge

    % Edge e1
    \foreach \t in {0.08,0.20,0.32,0.44,0.56,0.68,0.80,0.92} {
        \draw[control]
        ($(v0)!\t!(v1)$) --
        ($(v0)!{\t+0.035}!(v1)$);
    }

    % Edge e2
    \foreach \t in {0.08,0.20,0.32,0.44,0.56,0.68,0.80,0.92} {
        \draw[control]
        ($(v1)!\t!(v2)$) --
        ($(v1)!{\t+0.035}!(v2)$);
    }

    % Edge e3
    \foreach \t in {0.08,0.20,0.32,0.44,0.56,0.68,0.80,0.92} {
        \draw[control]
        ($(v1)!\t!(v3)$) --
        ($(v1)!{\t+0.035}!(v3)$);
    }

    % Edge e4
    \foreach \t in {0.08,0.20,0.32,0.44,0.56,0.68,0.80,0.92} {
        \draw[control]
        ($(v3)!\t!(v4)$) --
        ($(v3)!{\t+0.035}!(v4)$);
    }

    % Edge e5
    \foreach \t in {0.08,0.20,0.32,0.44,0.56,0.68,0.80,0.92} {
        \draw[control]
        ($(v3)!\t!(v5)$) --
        ($(v3)!{\t+0.035}!(v5)$);
    }

    % Legend
    \draw[stochastic] (0.8,2.8) -- (1.5,2.8);
    \node[label, right] at (1.7,2.8)
        {stochastic edges $e_2$ and $e_4$};

    \draw[deterministic] (0.8,2.3) -- (1.5,2.3);
    \node[label, right] at (1.7,2.3)
        {deterministic edges $e_1$, $e_3$ and $e_5$};

    % Control sampling set legend
    \foreach \x in {0.8,1.0,1.2,1.4} {
        \draw[control] (\x,1.8) -- ++(0.06,0);
    }
    \node[label, right] at (1.7,1.8)
        {control sampling set $\omega$};

    \end{tikzpicture}

    \caption{Schematic representation of a hybrid
    metric tree with five edges.
    Dark blue edges $e_{2,4}$ represent stochastic dynamics, black edges $e_{1,3,5}$
    represent deterministic dynamics, and separated red
    dashed segments indicate the distributed control sampling set
    $\omega$ along the edges.}

    \label{fig:controlled-tree}
\end{figure}
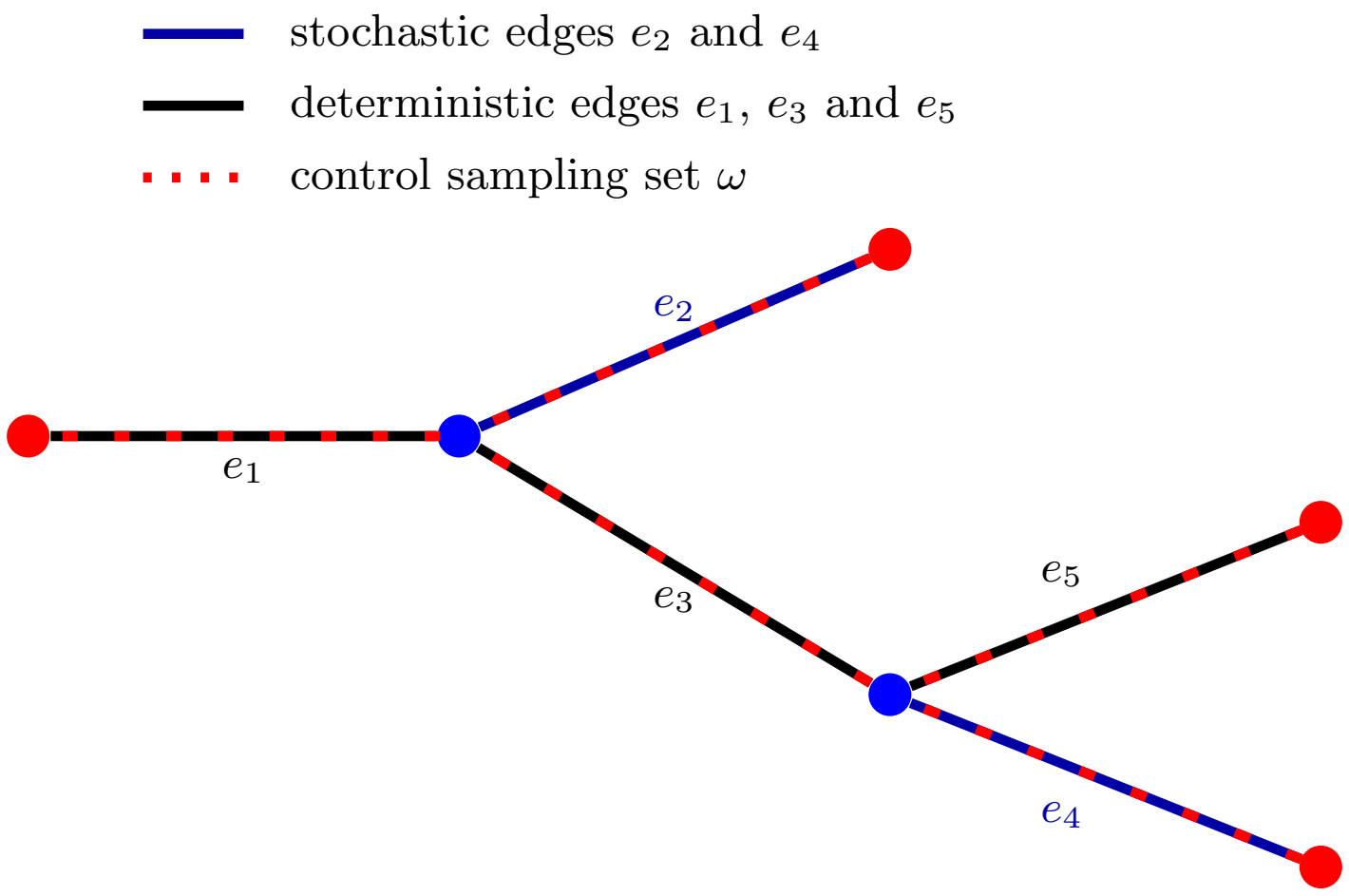

The geometry of the controlled hybrid tree is illustrated in
Figure~\ref{fig:controlled-tree}. The dark blue edges correspond to stochastic
heat equations, the black edges correspond to deterministic (with possibly random coefficients) heat equations,
and the red dashed segments indicate the spatial control/observation region
\(\omega\), which is assumed to satisfy the sampling condition introduced in the sequel. For example, this configuration can represent a
district-heating network, where stochastic edges model heat-transfer pipes
affected by fluctuating demand, while deterministic edges represent pipes
operating under controlled or predictable conditions.

Let $\omega\subset G$ be a measurable observation region and write
\[
\omega=\bigcup_{e\in E}\omega_e,
\qquad
\omega_e=\omega\cap e.
\]
Throughout the paper, we assume that the control region $\omega$ satisfies the $(\gamma,\rho)$-sampling condition introduced in Subsection~\ref{sec3}. In particular, the separated red portions in Figure~\ref{fig:controlled-tree} represent the set $\omega$, which, under this geometric condition, is required to be sufficiently well distributed along all edges of the tree. We also fix a measurable set $E_T\subset(0,T)$ of positive Lebesgue measure, that is, $|E_T|>0$, where $|\cdot|$ denotes the one-dimensional Lebesgue measure. The distributed control acts on the space--time region $E_T\times\omega$.

For the boundary conditions, we decompose the set of exterior vertices as
\[
V_{\mathrm{ext}}
=
V_{\mathrm{ext}}^D\cup V_{\mathrm{ext}}^N,
\qquad
V_{\mathrm{ext}}^D\cap V_{\mathrm{ext}}^N=\varnothing,
\]
where \(V_{\mathrm{ext}}^D\) and \(V_{\mathrm{ext}}^N\) denote the
exterior vertices at which Dirichlet and Neumann boundary conditions,
respectively, are imposed.

We now formulate the controlled hybrid heat system on the metric tree \(G\). The model describes heat evolution along the edges, accounting for localized stochastic forcing on $E_{\mathrm{sto}}$ and the absence of direct stochastic forcing on $E_{\mathrm{det}}$, where the coefficients may  be random. The edge dynamics are coupled through transmission conditions at the vertices. A distributed control $u$, supported on the space--time region $E_T\times\omega$, is introduced to regulate the temperature throughout the network. The controlled  system is given by
\begin{align}
\label{eq:state-system}
{\normalsize\begin{aligned}
\begin{cases}
dy_e-\partial_{xx}y_e\,dt
=
\left(
a_e(t)y_e+
\chi_{E_T}(t)\chi_{\omega_e}(x)u_e
\right)dt
+
b_e(t)y_e\,dW_e(t),
&e\in E_{\mathrm{sto}},\quad(t,x)\in(0,T)\times e,
\\[2mm]
\partial_t y_e-\partial_{xx}y_e
=
a_e(t)y_e+
\chi_{E_T}(t)\chi_{\omega_e}(x)u_e,
&e\in E_{\mathrm{det}},\quad(t,x)\in(0,T)\times e,
\\[2mm]
y_e(t,v)=y_{e'}(t,v),
&e,e'\in E_v,\quad v\in V_{\mathrm{int}},\quad t\in(0,T),
\\[2mm]
\displaystyle
\sum_{e\in E_v}\partial_{\nu_e}y_e(t,v)=0,
&v\in V_{\mathrm{int}},\quad t\in(0,T),
\\[2mm]
\begin{cases}
y(t,v)=0,
&v\in V_{\mathrm{ext}}^D,\quad t\in(0,T),
\\[2mm]
\partial_{\nu_e}y_e(t,v)=0,
&v\in V_{\mathrm{ext}}^N,\quad e\in E_v,\quad t\in(0,T),
\end{cases}
\\[2mm]
y_e(0,x)=y_e^0(x),
&e\in E,\quad x\in e,
\end{cases}
\end{aligned}}
\end{align}
where equation~\eqref{eq:state-system}\textsubscript{3} represents the continuity conditions, while equation~\eqref{eq:state-system}\textsubscript{4} describes the Kirchhoff transmission conditions at the interior vertices. At the exterior vertices, we impose mixed Dirichlet and Neumann boundary conditions: \eqref{eq:state-system}\textsubscript{5} specifies the Dirichlet condition on \(V_{\mathrm{ext}}^D\), whereas \eqref{eq:state-system}\textsubscript{6} specifies the Neumann condition on \(V_{\mathrm{ext}}^N\). The continuity condition ensures that the temperature is uniquely defined at each interior vertex, while the Kirchhoff condition expresses the conservation of flux through the network. At the Neumann exterior vertices, no flux leaves the network, whereas the temperature is fixed at zero at the Dirichlet exterior vertices. Finally, \eqref{eq:state-system}\textsubscript{7} is the initial
condition such that
\[
y^0=(y^0_e)_{e\in E}\in L^2_{\mathcal F_0}\bigl(\Omega;L^2(G)\bigr),
\]
where the space \(L^2(G)\) is defined in \eqref{spaceL2tree}--\eqref{spaceL2treeinnerp}. The coefficients $a_e,b_e:\Omega\times(0,T)\to\mathbb R$, $e\in E$, are given
stochastic processes, progressively measurable with respect to
$\{\mathcal F_t\}_{t\geq0}$, satisfying
\[
a_e\in L^\infty_{\mathcal F}(0,T),\ e\in E,
\qquad
b_e\in L^\infty_{\mathcal F}(0,T),\ e\in E_{\mathrm{sto}}.
\]
Thus, randomness may enter through the coefficients $a_e$ on every edge, while the direct Brownian forcing $dW_e$ acts only on the stochastic  edges $e\in E_{\mathrm{sto}}$. Accordingly, the designation $E_{\mathrm{det}}$ refers only to the absence of direct Brownian forcing and does not imply that the corresponding state components $y_e$ are deterministic. Indeed, these components may still exhibit randomness through the random coefficients $a_e$.  Due to the spectral approach employed in this paper, we assume that the coefficients $a_e$ and $b_e$ are independent of the spatial variable. Allowing these coefficients to depend on the spatial variable remains an open problem. The control is $u=(u_e)_{e\in E}$, and each component
$u_e$ is assumed to satisfy
\[
u_e\in L^2_{\mathcal F}\bigl(0,T;L^2(e)\bigr),
\qquad
\operatorname{supp}u_e\subset E_T\times\omega_e,
\quad e\in E,
\]
so that $u\in L^2_{\mathcal F}(0,T;L^2(G))$ with
$\operatorname{supp}u\subset E_T\times\omega$.

The main objective of this paper is to establish the distributed null
controllability of system \eqref{eq:state-system}, in the following
sense.
\begin{df}
The system \eqref{eq:state-system} is said to be
\textit{distributed null controllable at time \(T\)} if, for every
initial datum
\(y^0\in L^2_{\mathcal F_0}(\Omega;L^2(G))\), there exists a control
\(u=(u_e)_{e\in E}\in L^2_{\mathcal F}(0,T;L^2(G))\), with
\(\operatorname{supp}u_e\subset E_T\times\omega_e\) for every
\(e\in E\), such that the corresponding solution satisfies
\[
y(T,x)=0,
\qquad x\in G,\quad \text{a.s.}
\]
\end{df}

For completeness, we also establish an approximate controllability
result, in the following sense.

\begin{df}
The system \eqref{eq:state-system} is said to be
\textit{approximately controllable at time \(T\)} if, for every
initial datum
\(y^0\in L^2_{\mathcal F_0}(\Omega;L^2(G))\), every target state
\(y^T\in L^2_{\mathcal F_T}(\Omega;L^2(G))\), and every
\(\varepsilon>0\), there exists a control
\(u=(u_e)_{e\in E}\in L^2_{\mathcal F}(0,T;L^2(G))\), with
\(\operatorname{supp}u_e\subset E_T\times\omega_e\) for every
\(e\in E\), such that the corresponding solution satisfies
\[
\mathbb E
\|y(T,\cdot)-y^T\|_{L^2(G)}^2
<\varepsilon.
\]
\end{df}
\medskip
\noindent
The main strategy of this paper relies on the analysis of the backward stochastic adjoint system associated with \eqref{eq:state-system}. Although stochastic forcing acts only on the edges in $E_{\mathrm{sto}}$, the continuity and Kirchhoff transmission conditions \eqref{eq:state-system}\textsubscript{3,4} couple the stochastic and non-stochastically forced components, preventing the system from decoupling into independent subsystems on $E_{\mathrm{sto}}$ and $E_{\mathrm{det}}$. Thus, both the forward system and its adjoint must be analyzed as a single coupled system. By combining a spectral inequality for the mixed
Dirichlet--Neumann Kirchhoff Laplacian with the Lebeau--Robbiano
strategy, we derive an observability inequality for the adjoint
system, which yields the null and approximate controllability of \eqref{eq:state-system}.

% ================================================================
% SECTION 2
% ================================================================

% ================================================================
% BOUNDARY NULL CONTROLLABILITY
% ================================================================

% ================================================================
% BOUNDARY NULL CONTROLLABILITY VIA AN EXTENSION
% ================================================================

\section{Functional Setting and Well-Posedness Results}
\label{sec2}

In this section, we introduce the functional framework for the metric tree and establish well-posedness of the hybrid  system \eqref{eq:state-system} and its adjoint equation. Although the stochastic perturbations act only on a subset of the edges, the continuity and Kirchhoff transmission conditions at the vertices couple the components of the network. The main operator governing the evolution is the mixed Kirchhoff Laplacian, whose spectral properties will be used in the sequel to establish the spectral inequality and the corresponding observability estimates.

%==============================================================
\subsection{The Mixed Kirchhoff Laplacian on a Finite Metric Tree}
%==============================================================

We work with the finite connected metric tree $G=(V,E)$ introduced in
Section~\ref{sec:problem}, with the edge decomposition
$E=E_{\mathrm{sto}}\cup E_{\mathrm{det}}$ and the vertex decomposition
$V=V_{\mathrm{int}}\cup V_{\mathrm{ext}}^D\cup V_{\mathrm{ext}}^N$ fixed
there, as well as the incidence sets $E_v$, $v\in V$. At vertices in
$V_{\mathrm{ext}}^D$ and $V_{\mathrm{ext}}^N$, we impose homogeneous
Dirichlet and Neumann boundary conditions, respectively. We consider the real Hilbert space
\begin{align}\label{spaceL2tree}
L^2(G)
=
\bigoplus_{e\in E}L^2(e),
\end{align}
endowed with the inner product
\begin{align}\label{spaceL2treeinnerp}
(y,z)_{L^2(G)}
=
\sum_{e\in E}
\int_e y_e(x)z_e(x)\,dx .
\end{align}

We first introduce the Sobolev space incorporating the continuity conditions at the interior vertices:

$$
H^1(G)
=
\left\{
\begin{array}{l}
y=(y_e)_{e\in E}:\ 
y_e\in H^1(e),\ e\in E,\\[1mm]
y_e(v)=y_{e'}(v),
\quad
\forall e,e'\in E_v,\quad
v\in V_{\mathrm{int}}
\end{array}
\right\},
$$
which is a Hilbert space with the inner product
$$
(y,z)_{H^1(G)}
=
\sum_{e\in E}\bigg[
\int_e y_e(x)z_e(x)\,dx
+
\int_e \partial_x y_e(x) \,\partial_x z_e(x)\,dx
\bigg].
$$

Analogously, we introduce the higher-order Sobolev space

$$
H^2(G)
=
\left\{
\begin{array}{l}
y=(y_e)_{e\in E}:\ 
y_e\in H^2(e),\ e\in E,\\[1mm]
y_e(v)=y_{e'}(v),
\quad
\forall e,e'\in E_v,\quad
v\in V_{\mathrm{int}},\\[1mm]
\displaystyle
\sum_{e\in E_v}\partial_{\nu_e}y_e(v)=0,
\quad
v\in V_{\mathrm{int}}
\end{array}
\right\},
$$
which is a Hilbert space with the inner product

$$
(y,z)_{H^2(G)}
=
\sum_{e\in E}\bigg[
\int_e y_e(x)z_e(x)\,dx
+
\int_e \partial_x y_e(x) \,\partial_x z_e(x)\,dx
+
\int_e \partial_{xx} y_e(x) \,\partial_{xx} z_e(x)\,dx
\bigg].
$$
Thus, $H^2(G)\subset H^1(G)$ with continuous embedding. In addition to the
continuity condition imposed in $H^1(G)$, the space $H^2(G)$ incorporates the
Kirchhoff flux-conservation condition at each interior vertex. This condition
is well defined since $y_e\in H^2(e)$ ensures that the outward normal
derivatives $\partial_{\nu_e}y_e(v)$ are well defined at the endpoints of
each edge. More precisely, if $e$ is parametrized by the interval  $(0,\ell_e)$, we set
\[
\partial_{\nu_e}y_e(v)=
\begin{cases}
-\partial_xy_e(0^+), & \text{if } v \text{ corresponds to } x=0,\\[2mm]
+\partial_xy_e(\ell_e^-), & \text{if } v \text{ corresponds to } x=\ell_e.
\end{cases}
\]
Thus, the Kirchhoff condition at an interior vertex $v$ is expressed as
\[
\sum_{e\in E_v}\partial_{\nu_e}y_e(v)=0.
\]
The spaces $H^1(G)$ and $H^2(G)$ are defined without imposing any
boundary conditions at the exterior vertices. We then define
\[
H_D^1(G)
=
\left\{
y\in H^1(G):
y(v)=0,\quad v\in V_{\mathrm{ext}}^D
\right\},
\]
equipped with the $H^1(G)$-norm. Since $H_D^1(G)$ is a closed subspace of the
Hilbert space $H^1(G)$, it is itself a Hilbert space.

Consider the  bilinear form: For any $y,z\in \mathcal{D}(\mathfrak a)$,
\[
\mathfrak a(y,z)
=
\sum_{e\in E}
\int_e \partial_x y_e(x) \,\partial_x z_e(x)\,dx,\qquad\mathcal{D}(\mathfrak a)=H_D^1(G).
\]

\begin{prop}
\label{prop:form-kirchhoff}
The form $\mathfrak a$ is densely defined, symmetric, non-negative, and
closed in $L^2(G)$.
\end{prop}

\begin{proof}
Since $G$ has finitely many edges, the space $C_c^\infty(G):=\bigoplus_{e\in E} C_c^\infty(e)$ is dense in $L^2(G)$ and is contained in $H_D^1(G)$. Hence,
$H_D^1(G)$ is dense in $L^2(G)$, and $\mathfrak a$ is densely defined.
Moreover,
\[
\mathfrak a(y,z)=\mathfrak a(z,y),
\qquad
\mathfrak a(y,y)
=
\sum_{e\in E}\int_e |\partial_x y_e(x)|^2\,dx
\geq 0.
\]
Define the form norm by
\[
\|y\|_{\mathfrak a}
:=
\bigl(\|y\|_{L^2(G)}^2+\mathfrak a(y,y)\bigr)^{1/2}.
\]
By the definition of the $H^1(G)$-norm,
\[
\|y\|_{\mathfrak a}=\|y\|_{H^1(G)},
\qquad y\in H_D^1(G).
\]
Since $H_D^1(G)$ is a closed subspace of the Hilbert space $H^1(G)$, it is
complete with respect to this norm. Therefore, $\mathfrak a$ is closed.
\end{proof}

The Neumann conditions at the vertices in $V_{\mathrm{ext}}^N$ are not
included in the form domain $H_D^1(G)$; instead, they arise as natural
boundary conditions in the domain of the associated operator. Similarly,
the Kirchhoff condition is not part of $H_D^1(G)$, but is imposed in
$H^2(G)$, where the normal derivatives $\partial_{\nu_e}y_e(v)$ are
well defined.

By the representation theorem for closed symmetric forms
\cite{ouhbaz2004}, there exists a unique self-adjoint, non-negative operator
\[
\mathcal L:\mathcal{D}(\mathcal L)\subset L^2(G)\longrightarrow L^2(G)
\]
such that
\[
\mathfrak a(y,z)
=
(\mathcal Ly,z)_{L^2(G)},
\qquad
y\in \mathcal{D}(\mathcal L),\quad z\in H_D^1(G).
\]
The operator $\mathcal L$ is the mixed Kirchhoff Laplacian and acts on each
edge as
\[
(\mathcal Ly)_e=-\partial_{xx}y_e,
\qquad e\in E,
\]
with domain
\[
\mathcal{D}(\mathcal L)
=
\left\{
y\in H^2(G)\cap H_D^1(G):
\partial_{\nu_e}y_e(v)=0
\ \text{for all }v\in V_{\mathrm{ext}}^N,\ e\in E_v
\right\}.
\]

\begin{prop}
\label{prop:selfadjoint-kirchhoff}
The mixed Kirchhoff Laplacian $\mathcal L$ is self-adjoint and non-negative
on $L^2(G)$. Moreover, $-\mathcal L$ generates an analytic contraction $C_0$-semigroup $(S(t))_{t\ge0}$ on $L^2(G)$. In addition, $\mathcal{D}(\mathcal L^{1/2})=H_D^1(G)$.
\end{prop}

Since $G$ is a finite metric tree, the embedding $H_D^1(G)\hookrightarrow L^2(G)$ is compact. Hence the resolvent of $\mathcal L$ is compact and the spectrum
is purely discrete (e.g., \cite[Theorem 3.1.1]{berkokoch}). Therefore, there exists a sequence of eigenvalues 
\[
0\leq\lambda_1\leq\lambda_2\leq\cdots,
\qquad
\lambda_n\longrightarrow+\infty,
\]
and an orthonormal basis $\{\varphi_n\}_{n\geq1}\subset\mathcal{D}(\mathcal L)$ of the space $L^2(G)$ such that
\[
\mathcal L\varphi_n=\lambda_n\varphi_n.
\]
In the mixed case, the eigenvalue $0$ may occur when the boundary conditions
do not eliminate the constant functions (this happens, for instance, when
$V_{\mathrm{ext}}^D=\varnothing$). For any real $\lambda\geq0$, we denote by
\[
P_{\mathcal L}(\lambda):L^2(G)\longrightarrow 
\operatorname{span}\{\varphi_n:\lambda_n\leq\lambda\}
\]
the spectral projector associated with the interval $[0,\lambda]$. Thus, for
$g\in L^2(G)$,
\[
P_{\mathcal L}(\lambda)g
=
\sum_{\lambda_n\leq\lambda}
(g,\varphi_n)_{L^2(G)}\varphi_n=
\sum_{\lambda_n\leq\lambda}
\left(
\sum_{e\in E}\int_e
g_e(x)\varphi_{n,e}(x)\,dx
\right)\varphi_n,
\]
where $g=(g_e)_{e\in E}$ and
$\varphi_n=(\varphi_{n,e})_{e\in E}$. These spectral projectors will play a crucial role in the subsequent derivation of our main observability inequality via the Lebeau–Robbiano strategy, which is the key ingredient in establishing our controllability result.

%==============================================================
\subsection{Well-Posedness Results}
%==============================================================

In this subsection, we establish the well-posedness of the hybrid heat equation \eqref{eq:state-system} and its associated adjoint system, both formulated in terms of the mixed Kirchhoff Laplacian $\mathcal L$ introduced in the previous subsection. Let $\mathcal H=L^2(G)$ denote
the state space. Since $E_{\mathrm{sto}}$ is finite, we set
\[
N_s:=\# E_{\mathrm{sto}},
\]
the cardinality of $E_{\mathrm{sto}}$. Let $W(t)=\bigl(W_e(t)\bigr)_{e\in E_{\mathrm{sto}}}$ be the $\mathbb{R}^{N_s}$-valued Brownian motion defined on the filtered
probability space $(\Omega,\mathcal F,(\mathcal F_t)_{t\geq0},\mathbb P)$. We now introduce the drift operator
\[
D_1(t)y
=
\bigl(a_e(t)y_e\bigr)_{e\in E},
\qquad
y=(y_e)_{e\in E}\in \mathcal H.
\]
We also introduce the diffusion operator
\[
D_2(t):\mathcal H\longrightarrow
\mathcal{L}_2(\mathbb{R}^{N_s};\mathcal H),
\]
where \(\mathcal L_2^0\equiv
\mathcal L_2(\mathbb R^{N_s};\mathcal H)\) denotes the space of
Hilbert--Schmidt operators from \(\mathbb R^{N_s}\) into \(\mathcal H\),
which, in this case, coincides with the space of bounded linear
operators \(\mathcal L(\mathbb R^{N_s};\mathcal H)\). The operator \(D_2(t)\) is defined as follows: for any
\(\eta=(\eta_e)_{e\in E_{\mathrm{sto}}}\in\mathbb R^{N_s}\),
\[
(D_2(t)y)\eta
=((D_2(t)y)\eta)_{e\in E}
=
\begin{cases}
b_e(t)y_e\eta_e,
&e\in E_{\mathrm{sto}},\\
0,
&e\in E_{\mathrm{det}},
\end{cases},\qquad
y=(y_e)_{e\in E}\in \mathcal H.
\]
Since the coefficients \(a_e\) and \(b_e\) are essentially bounded, the
operators \(D_1(t)\) and \(D_2(t)\) are uniformly bounded with respect to
\((t,\xi)\in[0,T]\times\Omega\). We also define the control operator
\[
B(t):L^2(\omega)\longrightarrow \mathcal H
\]
edge-wise by extension by zero:
\[
(B(t)u)_e
=
\begin{cases}
\chi_{E_T}(t)u_e, & e\in E,\\[1mm]
0, & \text{outside } \omega_e,
\end{cases}
\qquad
u=(u_e)_{e\in E}\in L^2(\omega).
\]
i.e.,
\[
B(t)u
=
\bigl(\chi_{E_T}(t)\chi_{\omega_e}u_e\bigr)_{e\in E}.
\]
Therefore, the stochastic equation \eqref{eq:state-system} can be written in the
abstract form
\begin{equation}\label{absteqa}
\left\{
\begin{aligned}
dy(t)
&=
\left(
-\mathcal Ly(t)
+
D_1(t)y(t)
+
B(t)u(t)
\right)dt
+
D_2(t)y(t)dW(t),
\\
y(0)&=y^0.
\end{aligned}
\right.
\end{equation}

Using the generation result of Proposition \ref{prop:selfadjoint-kirchhoff}
and Theorem 3.24 from \cite{lu2021mathematical}, we have the following
well-posedness result.

\begin{thm}
Let $y^0=(y^0_e)_{e\in E}\in
L^2_{\mathcal F_0}(\Omega;L^2(G))$
and $u=(u_e)_{e\in E}\in
L^2_{\mathcal F}(0,T;L^2(\omega))$. Then equation \eqref{absteqa}
(and hence \eqref{eq:state-system}) admits a unique mild solution
\[
y=(y_e)_{e\in E}\in
L^2_{\mathcal F}
\left(
\Omega;
C([0,T];L^2(G))
\right)
\cap
L^2_{\mathcal F}
\left(
0,T;H^1_D(G)
\right),
\]
which is given by
\[
\begin{aligned}
y(t)
={}&
S(t)y^0
+
\int_0^t
S(t-s)
\left(
D_1(s)y(s)+B(s)u(s)
\right)ds
\\
&+
\int_0^t
S(t-s)D_2(s)y(s)dW(s).
\end{aligned}
\]
Moreover, there exists a constant $C_T>0$, depending only on $T$ and the
bounds of the coefficients $a_e$ and $b_e$, such that
\[
\mathbb E\Big[
\max_{0\leq t\leq T}
\|y(t)\|_{L^2(G)}^2\Big]
+
\mathbb E
\int_0^T
\|y(t)\|_{H^1_D(G)}^2\,dt
\leq
C_T
\left(
\mathbb E
\|y^0\|_{L^2(G)}^2
+
\mathbb E
\int_0^T
\|u(t)\|_{L^2(\omega)}^2\,dt
\right).
\]
\end{thm}

We now consider the following adjoint backward stochastic
system associated with equation~\eqref{eq:state-system}:
\begin{align}
\label{eq:state-systemadjoint}
\begin{aligned}
\begin{cases}
dz_e+\partial_{xx}z_e\,dt
=
\left(
-a_e(t)z_e-b_e(t)Z_{e,e}
\right)dt
+
\displaystyle\sum_{j\in E_{\mathrm{sto}}}
Z_{e,j}\,dW_j(t),
\\
\hfill e\in E_{\mathrm{sto}},
\quad (t,x)\in(0,T)\times e,
\\[2mm]
\partial_t z_e+\partial_{xx}z_e
=
-a_e(t)z_e,\qquad
\hfill e\in E_{\mathrm{det}},
\quad (t,x)\in(0,T)\times e,
\\[2mm]
z_e(t,v)=z_{e'}(t,v),
\quad e,e'\in E_v,
\quad v\in V_{\mathrm{int}},
\\[2mm]
\displaystyle
\sum_{e\in E_v}\partial_{\nu_e}z_e(t,v)=0,
\quad v\in V_{\mathrm{int}},
\\[2mm]
\begin{cases}
z(t,v)=0,
&v\in V_{\mathrm{ext}}^D,
\\[2mm]
\partial_{\nu_e}z_e(t,v)=0,
&e\in E_v,\quad v\in V_{\mathrm{ext}}^N,
\end{cases}
\\[2mm]
z_e(T,x)=z_e^T(x),
\quad e\in E,\quad x\in e,
\end{cases}
\end{aligned}
\end{align}
where \(
z^T=(z_e^T)_{e\in E}
\in L^2_{\mathcal F_T}(\Omega;L^2(G))
\) is the terminal condition. For each stochastic edge \(e\in E_{\mathrm{sto}}\), the
martingale integrand is the family
\[
Z_e=(Z_{e,j})_{j\in E_{\mathrm{sto}}},
\]
where \(Z_{e,j}\) is associated with the Brownian motion
\(W_j\) on the edge $e$. In particular, only the diagonal component
\(Z_{e,e}\) appears in the drift term of the adjoint equation. System \eqref{eq:state-systemadjoint} has this form by virtue of the martingale representation theorem, since the filtration $\{\mathcal F_t\}_{t\geq 0}$ is taken to be the natural filtration generated by the family $\{W_e\}_{e\in E_{\mathrm{sto}}}$.

The adjoint equation~\eqref{eq:state-systemadjoint} can be
written in the following abstract backward stochastic equation:
\begin{equation}\label{backeqa}
\left\{
\begin{aligned}
dz(t)
&=
\left(
\mathcal L z(t)
-D_1(t)^*z(t)
-D_2(t)^*Z(t)
\right)dt
+
\sum_{j\in E_{\mathrm{sto}}}Z_j(t)\,dW_j(t),
\\
z(T)&=z^T.
\end{aligned}
\right.
\end{equation}
Here, \(D_1(t)^*\) and \(D_2(t)^*\) denote the adjoint operators
of \(D_1(t)\) and \(D_2(t)\), respectively, while
\(Z=(Z_j)_{j\in E_{\mathrm{sto}}}\) denotes the family of
martingale integrands, where, for each
$j\in E_{\mathrm{sto}}$,
\[
Z_j(t)=\bigl(Z_{e,j}(t)\bigr)_{e\in E_{\mathrm{sto}}},
\]
with the components on deterministic edges set equal to
zero. In particular, $Z_{e,j}$ denotes the integrand
associated with the Brownian motion $W_j$ in the backward
equation for $z_e$. The operator \(D_1(t)^*\) is the
multiplication operator associated with the coefficients
\(a_e(t)\), while \(D_2(t)^*\) is defined by
\begin{align}\label{adjoiD2}
\bigl(D_2(t)^*Z(t)\bigr)_e
=
\begin{cases}
b_e(t)Z_{e,e}(t),
&e\in E_{\mathrm{sto}},\\
0,
&e\in E_{\mathrm{det}}.
\end{cases}
\end{align}
Indeed, the expression of $D_2(t)^*$ follows from the definition of the
Hilbert--Schmidt inner product. For every $y\in \mathcal{H}$ and
$Z=(Z_j)_{j\in E_{\mathrm{sto}}}\in
\mathcal L_2^0$, we have
\[
\begin{aligned}
( D_2(t)y,Z)_{\mathcal L_2^0}
&=\sum_{j\in E_{\mathrm{sto}}}
( (D_2(t)y)q_j,Z q_j)_{\mathcal{H}}\\
&=\sum_{j\in E_{\mathrm{sto}}}
( (D_2(t)y)q_j,Z_j)_{\mathcal{H}}\\
&=\sum_{j\in E_{\mathrm{sto}}}
\int_{e_j}b_j(t)y_jZ_{j,j}\,dx\\
&=( y,D_2(t)^*Z)_{\mathcal{H}},
\end{aligned}
\]
where $\{q_j\}_{j\in E_{\mathrm{sto}}}$ denotes the canonical
orthonormal basis of $\mathbb R^{N_s}$. This proves the claimed
expression \eqref{adjoiD2} for $D_2(t)^*$. On the other hand, since \(D_1(t)\) is a real-valued multiplication operator,
it is easy to see that
\[
D_1(t)^*=D_1(t).
\]

Using the generation result of Proposition
\ref{prop:selfadjoint-kirchhoff} and Theorem 4.11 from
\cite{lu2021mathematical}, we obtain the following
well-posedness result.

\begin{thm}
For every terminal condition
\(
z^T\in L^2_{\mathcal F_T}(\Omega;L^2(G)),
\) there exists a unique adapted solution \((z,Z)\) of the
backward stochastic equation~\eqref{backeqa}
(and hence of~\eqref{eq:state-systemadjoint}) such that
\[
z=(z_e)_{e\in E}\in
L^2_{\mathcal F}
\left(
\Omega;C([0,T];L^2(G))
\right)
\cap
L^2_{\mathcal F}
\left(
0,T;H_D^1(G)
\right),
\]
and
\[
Z=(Z_j)_{j\in E_{\mathrm{sto}}}
\in
L^2_{\mathcal F}
\left(
0,T;
\mathcal L_2(\mathbb R^{N_s},L^2(G))
\right).
\]
Moreover, there exists a constant \(C_T>0\) such that

\[
\begin{aligned}
&
\mathbb E
\Big[\max_{0\leq t\leq T}
\|z(t)\|_{L^2(G)}^2\Big]
+
\mathbb E
\int_0^T
\|z(t)\|_{H_D^1(G)}^2\,dt
\\
&\qquad
+
\mathbb E
\int_0^T
\|Z(t)\|_{\mathcal L_2(\mathbb R^{N_s},L^2(G))}^2\,dt
\\
&\leq
C_T\,
\mathbb E
\|z^T\|_{L^2(G)}^2.
\end{aligned}
\]
\end{thm}

% ================================================================
% SECTION 3: DUALITY RELATION
% ================================================================

We finally establish the duality relation between the state
controlled equation~\eqref{eq:state-system} and the backward
adjoint equation~\eqref{eq:state-systemadjoint}.

\begin{prop}
\label{prop:duality-relation}
Let $y^0\in L^2_{\mathcal F_0}(\Omega;L^2(G))$, $u\in L^2_{\mathcal F}(0,T;L^2(\omega))$, $z^T\in L^2_{\mathcal F_T}(\Omega;L^2(G))$. Let \(y\) be the unique mild solution of
\eqref{eq:state-system} and \((z,Z)\) be the unique solution of
\eqref{eq:state-systemadjoint}. Then
\begin{equation}\label{dualrelation}
\begin{aligned}
&\mathbb E\bigl(y(T),z^T\bigr)_{L^2(G)}
-
\mathbb E\bigl(y^0,z(0)\bigr)_{L^2(G)}
\\
&\qquad=
\mathbb E\int_0^T\int_\omega
\chi_{E_T}(t)u(t,x)z(t,x)\,dx\,dt.
\end{aligned}
\end{equation}
\end{prop}

\begin{proof}
The proof is based on It\^o's formula applied to the
\(L^2(G)\)-inner product \((y(t),z(t))_{L^2(G)}\).
More precisely, we have
\[
(y(t),z(t))_{L^2(G)}
=
\sum_{e\in E}\int_e y_e(t,x)z_e(t,x)\,dx.
\]
Applying It\^o's formula on each stochastic edge and the
ordinary product rule on each deterministic edge, we obtain
\[
\begin{aligned}
d(y(t),z(t))_{L^2(G)}
={}&
\sum_{e\in E_{\mathrm{sto}}}
\int_e z_e\,dy_e\,dx
+
\sum_{e\in E_{\mathrm{det}}}
\int_e z_e\,\partial_t y_e\,dx\,dt
\\
&+
\sum_{e\in E_{\mathrm{sto}}}
\int_e y_e\,dz_e\,dx
+
\sum_{e\in E_{\mathrm{det}}}
\int_e y_e\,\partial_t z_e\,dx\,dt
\\
&+
\sum_{e\in E_{\mathrm{sto}}}
\int_e d[y_e,z_e]_t\,dx.
\end{aligned}
\]
By the state equation \eqref{eq:state-system} and its adjoint \eqref{backeqa}, for every
\(e\in E_{\mathrm{sto}}\), we have
\[
\begin{aligned}
dy_e
={}&
\left(
\partial_{xx}y_e+a_e(t)y_e
+\chi_{E_T}(t)\chi_{\omega_e}(x)u_e
\right)dt
\\
&+b_e(t)y_e\,dW_e(t),
\\[2mm]
dz_e
={}&
\left(
-\partial_{xx}z_e-a_e(t)z_e
-b_e(t)Z_{e,e}
\right)dt
\\
&+
\sum_{j\in E_{\mathrm{sto}}}
Z_{e,j}\,dW_j(t).
\end{aligned}
\]
Since the Brownian motions are independent, the quadratic
covariation term is given by
\[
d[y_e,z_e]_t
=
b_e(t)y_e(t,x)Z_{e,e}(t,x)\,dt.
\]
For \(e\in E_{\mathrm{det}}\), the corresponding equations
are deterministic and no quadratic covariation term appears. Substituting these expressions into It\^o's formula and
summing over all edges yields
\[
\begin{aligned}
d(y(t),z(t))_{L^2(G)}
={}&
\sum_{e\in E}
\int_e
\left(
\partial_{xx}y_e\,z_e
-y_e\,\partial_{xx}z_e
\right)\,dx\,dt
\\
&+
\sum_{e\in E}
\int_e
\left(
a_e(t)y_ez_e-a_e(t)y_ez_e
\right)\,dx\,dt
\\
&+
\sum_{e\in E_{\mathrm{sto}}}
\int_e
\left(
-b_e(t)y_eZ_{e,e}
+b_e(t)y_eZ_{e,e}
\right)\,dx\,dt
\\
&+
\sum_{e\in E}
\int_e
\chi_{E_T}(t)\chi_{\omega_e}(x)
u_e(t,x)z_e(t,x)\,dx\,dt
\\
&+dM(t),
\end{aligned}
\]
where the continuous local martingale \(M\) is given by
\[
\begin{aligned}
M(t)
={}&
\sum_{e\in E_{\mathrm{sto}}}
\int_0^t\int_e
\bigg[ \sum_{j\in E_{\mathrm{sto}}} y_e(s,x)Z_{e,j}(s,x)\,dW_j(s)
+
 b_e(s)y_e(s,x)z_e(s,x) dW_e(s)\,
\bigg]\,dx \,ds.
\end{aligned}
\]
Thus, the zeroth-order terms involving \(a_e\) cancel,
and the terms involving \(b_e\) cancel exactly with the
corresponding quadratic covariation terms. It follows that
\[
\begin{aligned}
d(y(t),z(t))_{L^2(G)}
={}&
\sum_{e\in E}
\int_e
\left(
\partial_{xx}y_e\,z_e
-y_e\,\partial_{xx}z_e
\right)\,dx\,dt
\\
&+
\sum_{e\in E}
\int_e
\chi_{E_T}(t)\chi_{\omega_e}(x)
u_e(t,x)z_e(t,x)\,dx\,dt
+dM(t).
\end{aligned}
\]
We now consider the diffusion terms. Integrating by parts
on each edge and using the outward normal derivatives, we
obtain
\[
\begin{aligned}
&\sum_{e\in E}
\int_e
\left(
\partial_{xx}y_e\,z_e
-y_e\,\partial_{xx}z_e
\right)\,dx
\\
&\quad=
\sum_{v\in V}\sum_{e\in E_v}
\left(
\partial_{\nu_e}y_e(t,v)z_e(t,v)
-y_e(t,v)\partial_{\nu_e}z_e(t,v)
\right).
\end{aligned}
\]
We show that all boundary contributions vanish. Indeed, let us first
consider \(v\in V_{\mathrm{int}}\). Since both \(y\) and \(z\) are
continuous at \(v\), we have
\[
y_e(t,v)=y(t,v),
\qquad
z_e(t,v)=z(t,v),
\qquad e\in E_v.
\]
Therefore, the contribution at \(v\) is
\[
\begin{aligned}
&z(t,v)\sum_{e\in E_v}\partial_{\nu_e}y_e(t,v)
-y(t,v)\sum_{e\in E_v}\partial_{\nu_e}z_e(t,v)
=0,
\end{aligned}
\]
by the Kirchhoff conditions satisfied by \(y\) and \(z\). If \(v\in V_{\mathrm{ext}}^D\), then
\[
y(t,v)=z(t,v)=0,
\]
and hence the corresponding boundary contribution
vanishes. Similarly, if \(v\in V_{\mathrm{ext}}^N\), then
\[
\partial_{\nu_e}y_e(t,v)
=
\partial_{\nu_e}z_e(t,v)=0,
\qquad e\in E_v,
\]
so that the corresponding boundary contribution also
vanishes. Consequently,
\[
\sum_{e\in E}
\int_e
\left(
\partial_{xx}y_e\,z_e
-y_e\,\partial_{xx}z_e
\right)\,dx=0.
\]
We thus obtain
\[
\begin{aligned}
d(y(t),z(t))_{L^2(G)}
={}
\sum_{e\in E}
\int_e
\chi_{E_T}(t)\chi_{\omega_e}(x)
u_e(t,x)z_e(t,x)\,dx\,dt
+dM(t).
\end{aligned}
\]
Equivalently,
\[
d(y(t),z(t))_{L^2(G)}
=
(B(t)u(t),z(t))_{L^2(G)}\,dt+dM(t).
\]
Integrating the last identity over \([0,T]\) and taking expectations in both sides, we obtain
\[
\begin{aligned}
&\mathbb E(y(T),z(T))_{L^2(G)}
-\mathbb E(y(0),z(0))_{L^2(G)}
\\
&\qquad=
\mathbb E\int_0^T
(B(t)u(t),z(t))_{L^2(G)}\,dt.
\end{aligned}
\]
Using \(y(0)=y^0\) and \(z(T)=z^T\), we get
\[
\begin{aligned}
&\mathbb E(y(T),z^T)_{L^2(G)}
-\mathbb E(y^0,z(0))_{L^2(G)}
\\
&\qquad=
\mathbb E\int_0^T
(B(t)u(t),z(t))_{L^2(G)}\,dt.
\end{aligned}
\]
Finally, by the definition of the control operator \(B(t)\),
\[
(B(t)u(t),z(t))_{L^2(G)}
=
\int_\omega
\chi_{E_T}(t)u(t,x)z(t,x)\,dx.
\]
Therefore,
\[
\begin{aligned}
&\mathbb E(y(T),z^T)_{L^2(G)}
-\mathbb E(y^0,z(0))_{L^2(G)}
\\
&\qquad=
\mathbb E\int_0^T\int_\omega
\chi_{E_T}(t)u(t,x)z(t,x)\,dx\,dt.
\end{aligned}
\]
This establishes the desired duality relation \eqref{dualrelation}.
\end{proof}

\section{Observability Inequality}
\label{sec4}

In this section, we introduce the notion of sampling sets and use a spectral
inequality for the mixed Dirichlet--Neumann Kirchhoff Laplacian $\mathcal{L}$
to derive an interpolation inequality. Then, by means of a Lebeau--Robbiano
argument, we obtain the key observability inequality for the adjoint system \eqref{eq:state-systemadjoint}.

\subsection{Sampling Sets and Spectral Inequality}
\label{sec3}

%==============================================================

In this subsection, we introduce the class of control sets, or equivalently by duality, observation sets, required for the Lebeau--Robbiano strategy. The notion of a sampling set guarantees that the
observation region is sufficiently distributed along the metric graph and
allows us to derive a spectral inequality for the Kirchhoff Laplacian with
mixed Dirichlet--Neumann boundary conditions at the exterior vertices. For more details on this notion, we
refer to \cite[Subsection 2.3]{EgidiEtAl}.

\begin{df}[Sampling set on an edge]
\label{def:sampling-edge}
Let $\gamma\in(0,1]$ and $\rho>0$. A measurable subset
$\omega_e\subset I_e$ is called a $(\gamma,\rho)$-sampling set in $I_e$ if
there exists a finite family of closed intervals
$(J_{e,k})_{k=1}^{N_e}$ in $\overline{I_e}$ such that
\begin{enumerate}[(i)]
\item
\[
\overline{I_e}=\bigcup_{k=1}^{N_e}J_{e,k},
\]
where $\overline{I_e}$ denotes the closure of $I_e$,

\item the interiors $\mathring{J}_{e,k}$ are mutually disjoint,

\item
\[
|J_{e,k}|\leq\rho,
\qquad
k=1,\dots,N_e,
\]

\item
\[
|\omega_e\cap J_{e,k}|
\geq
\gamma |J_{e,k}|,
\qquad
k=1,\dots,N_e.
\]
\end{enumerate}
\end{df}

\begin{df}[Sampling set on the metric tree]
\label{def:sampling-tree}
A measurable subset $\omega\subset G$ is called a $(\gamma,\rho)$-sampling set
in $G$ if, for every edge $e\in E$, the restriction
$\omega_e=\omega\cap I_e$ is a $(\gamma,\rho)$-sampling set on $I_e$.
\end{df}

The sampling property means that the observation region occupies a fixed
positive proportion of every admissible subinterval of each edge. Therefore,
the observation cannot be concentrated only near a vertex or on a small part
of the graph. In particular, the condition provides a uniform quantitative
distribution of the observation region along all edges of the finite tree.

For the controllability problem, we assume throughout that the control region $\omega\subset G$
is a $(\gamma,\rho)$-sampling set for some constants
\[
\gamma\in(0,1],
\qquad
\rho>0.
\]

Under this assumption, the spectral inequality established below will be
applied to finite spectral subspaces of the mixed Kirchhoff Laplacian
$\mathcal L$. This spectral estimate is the key ingredient in the
Lebeau--Robbiano argument used later to obtain the observability and
controllability results.

%==============================================================
%\subsection{Spectral inequality}
%==============================================================

From Section \ref{sec2}, we recall the spectral properties of the operator
$\mathcal L$. There exists an orthonormal basis
$\{\varphi_k\}_{k\geq1}\subset\mathcal{D}(\mathcal{L})$ of $L^2(G)$ satisfying
\[
\mathcal L\varphi_k=\lambda_k\varphi_k,
\]
where
\[
0\leq\lambda_1\leq\lambda_2\leq\cdots,
\qquad
\lambda_k\longrightarrow+\infty.
\]
For every $\lambda\geq0$, the spectral projection associated with the
eigenvalues contained in $[0,\lambda]$ is given by: For every $g\in L^2(G)$
\[
P_{\mathcal L}(\lambda)g
=
\sum_{\lambda_k\leq\lambda}
(g,\varphi_k)_{L^2(G)}\varphi_k
=
\sum_{\lambda_k\leq\lambda}
\left(
\sum_{e\in E}\int_e
g_e(x)\varphi_{k,e}(x)\,dx
\right)\varphi_k,
\]
where $g=(g_e)_{e\in E}$ and
$\varphi_k=(\varphi_{k,e})_{e\in E}$.

We have the following spectral inequality.

\begin{lm}[Spectral inequality on sampling sets]
\label{thm:spectral-inequality}

Let $G$ be a finite metric tree and let $\mathcal L$ be the mixed Kirchhoff
Laplacian described in Section \ref{sec2}. Assume that $\omega\subset G$ is a
$(\gamma,\rho)$-sampling set. Then there exists a constant $C>0$, depending
only on $G$, $\gamma$, $\rho$, and the choice of the Dirichlet and Neumann
boundary vertices, such that, for every $\lambda\geq0$ and every
\[
f\in\operatorname{Ran}P_{\mathcal L}(\lambda)
=
\operatorname{span}\{\varphi_k:\lambda_k\leq\lambda\},
\]
one has
\begin{equation}
\label{eq:spectral-ineq}
\|f\|_{L^2(G)}^2
\leq
C e^{C\sqrt{\lambda}}
\|\chi_\omega f\|_{L^2(G)}^2.
\end{equation}
Equivalently, for every finite sequence of real coefficients
$(a_k)_{\lambda_k\leq\lambda}$,
\[
\sum_{\lambda_k\leq\lambda}|a_k|^2
\leq
C e^{C\sqrt{\lambda}}
\int_\omega
\left|
\sum_{\lambda_k\leq\lambda}
a_k\varphi_k(x)
\right|^2dx.
\]

\end{lm}

\begin{proof}

The result follows from the Logvinenko--Sereda-type spectral estimates for one-dimensional vector-valued self-adjoint operators established in
\cite{EgidiEtAl}. The framework developed there applies to self-adjoint
realizations of one-dimensional Laplacians with general vertex conditions
and, in particular, includes the standard Kirchhoff realization on metric
graphs as well as realizations with Dirichlet, Neumann, and mixed boundary
conditions. In the present setting, $\mathcal L$ is a self-adjoint realization
of the free Laplacian on the finite metric tree $G$, with continuity and
Kirchhoff conditions at the interior vertices and mixed Dirichlet--Neumann
conditions at the exterior vertices. Moreover, the $(\gamma,\rho)$-sampling
assumption on $\omega$ is precisely the type of quantitative distribution
condition required in the corresponding spectral estimate. Applying the
spectral inequality of \cite[Theorem 2.3]{EgidiEtAl} to the spectral
subspace $\operatorname{Ran}P_{\mathcal L}(\lambda)$ implies 
\[
\|f\|_{L^2(G)}^2
\leq
C e^{C\sqrt{\lambda}}
\|\chi_\omega f\|_{L^2(G)}^2
\]
for every $f\in\operatorname{Ran}P_{\mathcal L}(\lambda)$. This gives the desired spectral estimate.
\end{proof}

%==============================================================
%%%%%%%%%%%%%%%%%%%%%%%%%%%%%%%%%%%%%%%%%%%%%%%%%%%%%%%%%%%%%%%%%%%%%%%%%%%%%%
%==============================================================
%%%%%%%%%%%%%%%%%%%%%%%%%%%%%%%%%%%%%%%%%%%%%%%%%%%%%%%%%%%%%%%%%%%%%%%%%%%%%%

\subsection{Interpolation Inequality}
%==============================================================

We next establish the interpolation estimate that connects the total energy
of the adjoint solution with its observation on the control region. This
estimate is a key ingredient in the Lebeau--Robbiano method.

Let $(z,Z)$ be the solution of the adjoint backward stochastic system
\eqref{eq:state-systemadjoint}. For $r>0$, we introduce the low- and
high-frequency projections as follows. For any $t\in[0,T]$,
\[
P_r z(t)
=
\sum_{\lambda_k\leq r}
(z(t),\varphi_k)_{L^2(G)}\varphi_k,
\]
and
\[
Q_r z(t)
=
\sum_{\lambda_k>r}
(z(t),\varphi_k)_{L^2(G)}\varphi_k.
\]

The spectral inequality provided in
Lemma~\ref{thm:spectral-inequality} gives a quantitative estimate of
the low-frequency part. In order to combine this estimate with the
dissipative properties of the backward stochastic system \eqref{eq:state-systemadjoint}, we prove
the following interpolation estimate.

\begin{prop}[Interpolation inequality]
\label{prop:interpolation}
Assume that $\omega\subset G$ is a $(\gamma,\rho)$-sampling set. Then there exists a
constant $C>0$, depending on the geometry of the metric tree, the sampling
parameters $(\gamma,\rho)$, and the bounds of the coefficients $a_e$ and $b_e$, such that
the solution $(z,Z)$ of \eqref{eq:state-systemadjoint} satisfies, for every
$t\in[0,T)$,
\begin{equation}
\label{eq:interpolation}
\begin{aligned}
\mathbb E
\|z(t)\|_{L^2(G)}^2
\leq{}
C\exp\left(\frac{C}{T-t}\right)
\left(
\mathbb E\|z(t)\|_{L^2(\omega)}^2
\right)^{1/2}
\times
\left(
\mathbb E\|z^T\|_{L^2(G)}^2
\right)^{1/2}.
\end{aligned}
\end{equation}
\end{prop}

\begin{proof}
We split the adjoint state $z$ into its low- and high-frequency components:
\begin{equation*}
z(t)=P_rz(t)+Q_rz(t).
\end{equation*}
Since $P_r$ and $Q_r$ are orthogonal spectral projections, we have
\begin{equation}
\label{eq11}
\|z(t)\|_{L^2(G)}^2
=
\|P_rz(t)\|_{L^2(G)}^2
+
\|Q_rz(t)\|_{L^2(G)}^2.
\end{equation}

\medskip
\noindent
\textbf{Low-frequency estimate.}

The low-frequency component satisfies
\[
P_rz(t)
\in
\operatorname{span}
\{\varphi_k:\lambda_k\leq r\}.
\]
Therefore, by the spectral inequality \eqref{eq:spectral-ineq}, we deduce
that, for every $t\in[0,T)$,
\begin{equation}
\label{eq22}
\|P_rz(t)\|_{L^2(G)}^2
\leq
Ce^{C\sqrt r}
\|\chi_\omega P_rz(t)\|_{L^2(G)}^2.
\end{equation}
Since
\[
P_rz(t)=z(t)-Q_rz(t),
\]
we have
\begin{align}
\label{eq33}
\begin{aligned}
\|\chi_\omega P_rz(t)\|_{L^2(G)}^2
&\leq
2\|\chi_\omega z(t)\|_{L^2(G)}^2
+
2\|\chi_\omega Q_rz(t)\|_{L^2(G)}^2
\\
&\leq
2\|z(t)\|_{L^2(\omega)}^2
+
2\|Q_rz(t)\|_{L^2(G)}^2.
\end{aligned}
\end{align}

Consequently, combining \eqref{eq11}, \eqref{eq22}, and \eqref{eq33},
and taking expectations, we obtain
\[
\begin{aligned}
\mathbb E\|z(t)\|_{L^2(G)}^2
\leq{}&
Ce^{C\sqrt r}
\mathbb E\|z(t)\|_{L^2(\omega)}^2
\\
&+
Ce^{C\sqrt r}
\mathbb E\|Q_rz(t)\|_{L^2(G)}^2
\\
&+
\mathbb E\|Q_rz(t)\|_{L^2(G)}^2.
\end{aligned}
\]
Thus,
\begin{equation}
\label{eq:low-frequency-interpolation}
\begin{aligned}
\mathbb E\|z(t)\|_{L^2(G)}^2
\leq{}&
Ce^{C\sqrt r}
\mathbb E\|z(t)\|_{L^2(\omega)}^2
\\
&+
Ce^{C\sqrt r}
\mathbb E\|Q_rz(t)\|_{L^2(G)}^2.
\end{aligned}
\end{equation}

\medskip
\noindent
\textbf{High-frequency estimate.}

The estimate of the high-frequency component requires some care in the
stochastic setting. Indeed, the high-frequency component cannot be estimated
simply by applying the deterministic semigroup decay to $Q_rz$. The required
estimate follows instead from a quantitative dissipation estimate for the
backward stochastic adjoint system \eqref{eq:state-systemadjoint}. More precisely, we show there exists a constant
$C>0$, depending only on the bounds of $D_1$ and $D_2$ (or equivalently on
$a$ and $b$), such that
\begin{equation}
\label{eq:high-frequency-dissipation}
\mathbb E\|Q_rz(t)\|_{L^2(G)}^2
\leq
C e^{-2r(T-t)}
\mathbb E\|z^T\|_{L^2(G)}^2.
\end{equation}
Indeed, from \eqref{backeqa}, it follows that $(Q_rz(t),Q_rZ(t))$ solves
the backward equation

\begin{equation}
\label{backeqasec}
\left\{
\begin{aligned}
dQ_rz(t)
={}&
\big(
\mathcal LQ_rz(t)
-D_1(t)^*Q_r(z(t))
-D_2^*(t)Q_r(Z(t))
\big)dt
\\
&+
\sum_{j\in E_{\mathrm{sto}}}
Q_rZ_j(t)\,dW_j(t),
\\
Q_rz(T)
={}&Q_rz^T.
\end{aligned}
\right.
\end{equation}

Let $\beta\in\mathbb R$ be a parameter that will be chosen sufficiently
large. Applying It\^o's formula to the quantity 
\[
e^{(2r-\beta)(T-s)}\|Q_rz(s)\|_{L^2(G)}^2,
\]
we obtain, for every $t\in[0,T)$,
\begin{align*}
&\mathbb{E}\|Q_rz^T\|_{L^2(G)}^2
-e^{(2r-\beta)(T-t)}
\mathbb{E}\|Q_rz(t)\|_{L^2(G)}^2
\\
&=
-(2r-\beta)
\mathbb{E}\int_t^T
e^{(2r-\beta)(T-s)}
\|Q_rz(s)\|_{L^2(G)}^2\,ds
\\
&\quad+
\mathbb{E}\int_t^T
e^{(2r-\beta)(T-s)}
\bigg\{
2\sum_{\lambda_k>r}
\lambda_k
|(z(s),\varphi_k)_{L^2(G)}|^2
\\
&\hspace{4cm}
-2(D_1(s)^*Q_r(z(s)),Q_rz(s))_{L^2(G)}
\\
&\hspace{4cm}
-2(D_2(s)^*Q_r(Z(s)),Q_rz(s))_{L^2(G)}
\\
&\hspace{4cm}+\sum_{j\in E_\mathrm{sto}}\|Q_rZ_j(s)\|_{ L^2(G)}^2
\bigg\}\,ds.
\end{align*}
Using the Cauchy--Schwarz and Young inequalities, together with the boundedness
of $D_1$ and $D_2$, we obtain
\begin{align*}
&\mathbb{E}\|Q_rz^T\|_{L^2(G)}^2
-e^{(2r-\beta)(T-t)}
\mathbb{E}\|Q_rz(t)\|_{L^2(G)}^2
\\
&\geq
-(2r-\beta)
\mathbb{E}\int_t^T
e^{(2r-\beta)(T-s)}
\|Q_rz(s)\|_{L^2(G)}^2\,ds
\\
&\quad+
\mathbb{E}\int_t^T
e^{(2r-\beta)(T-s)}
\bigg\{
2\sum_{\lambda_k>r}
\lambda_k
|(z(s),\varphi_k)_{L^2(G)}|^2
\\
&\hspace{4cm}
-2\|D_1(s)\|\,\|Q_rz(s)\|_{L^2(G)}^2
-\|D_2(s)\|^2
\|Q_rz(s)\|_{L^2(G)}^2
\bigg\}\,ds.
\end{align*}
Since
\[
\|Q_rz(s)\|_{L^2(G)}^2
=
\sum_{\lambda_k>r}
|(z(s),\varphi_k)_{L^2(G)}|^2,
\]
and $\lambda_k>r$ on the high-frequency subspace, it follows that
\begin{align*}
&\mathbb{E}\|Q_rz^T\|_{L^2(G)}^2
-e^{(2r-\beta)(T-t)}
\mathbb{E}\|Q_rz(t)\|_{L^2(G)}^2
\\
&\geq
\mathbb{E}\int_t^T
\left(
\beta
-2\|D_1(s)\|
-\|D_2(s)\|^2
\right)
e^{(2r-\beta)(T-s)}
\|Q_rz(s)\|_{L^2(G)}^2\,ds.
\end{align*}
By choosing $\beta$ sufficiently large, for instance
\[
\beta=
2\|D_1\|_{\infty}
+\|D_2\|_{\infty}^2,
\]
we obtain
\begin{equation}
\label{ineqq1sec}
\mathbb E\|Q_rz(t)\|_{L^2(G)}^2
\leq
e^{-(2r-\beta)(T-t)}
\mathbb E\|Q_rz^T\|_{L^2(G)}^2.
\end{equation}
Moreover, we have
\begin{equation}
\label{ineqq2sec}
\|Q_rz^T\|_{L^2(G)}^2
\leq
\|z^T\|_{L^2(G)}^2.
\end{equation}
Taking \eqref{ineqq1sec} and \eqref{ineqq2sec} together, we deduce the desired
estimate \eqref{eq:high-frequency-dissipation}, after absorbing the factor
$e^{\beta(T-t)}$ into the constant $C$.

We now combine \eqref{eq:low-frequency-interpolation} and
\eqref{eq:high-frequency-dissipation} to obtain
\[
\begin{aligned}
\mathbb E\|z(t)\|_{L^2(G)}^2
\leq{}&
C e^{C\sqrt r}
\mathbb E\|z(t)\|_{L^2(\omega)}^2
+
C e^{C\sqrt r-2r(T-t)}
\mathbb E\|z^T\|_{L^2(G)}^2.
\end{aligned}
\]
Hence,
\begin{equation}
\label{ineqqinteinsec}
\begin{aligned}
\mathbb E\|z(t)\|_{L^2(G)}^2
\leq{}&
C e^{C\sqrt r-r(T-t)}
\Big(
e^{r(T-t)}
\mathbb E\|z(t)\|_{L^2(\omega)}^2
+
e^{-r(T-t)}
\mathbb E\|z^T\|_{L^2(G)}^2
\Big).
\end{aligned}
\end{equation}
Notice that
\[
C\sqrt r-r(T-t)
\leq
\frac{C}{T-t}.
\]
Therefore, \eqref{ineqqinteinsec} implies
\begin{equation}
\label{ineq1finpro1}
\begin{aligned}
\mathbb E\|z(t)\|_{L^2(G)}^2
\leq{}&
C e^{C/(T-t)}
\Big(
e^{r(T-t)}
\mathbb E\|z(t)\|_{L^2(\omega)}^2
+
e^{-r(T-t)}
\mathbb E\|z^T\|_{L^2(G)}^2
\Big).
\end{aligned}
\end{equation}
We now choose
\[
r=
\frac{1}{2(T-t)}
\log\left(
\frac{\mathbb E\|z^T\|_{L^2(G)}^2}
{\mathbb E\|z(t)\|_{L^2(\omega)}^2}
\right)>0.
\]
Then
\begin{equation}
\label{ineq1finpro2}
e^{r(T-t)}
\mathbb E\|z(t)\|_{L^2(\omega)}^2
=
e^{-r(T-t)}
\mathbb E\|z^T\|_{L^2(G)}^2
=
\left(
\mathbb E\|z(t)\|_{L^2(\omega)}^2
\right)^{1/2}
\left(
\mathbb E\|z^T\|_{L^2(G)}^2
\right)^{1/2}.
\end{equation}
Consequently, combining \eqref{ineq1finpro1} and
\eqref{ineq1finpro2}, we find
\[
\begin{aligned}
\mathbb E\|z(t)\|_{L^2(G)}^2
\leq{}&
C e^{C/(T-t)}
\left(
\mathbb E\|z(t)\|_{L^2(\omega)}^2
\right)^{1/2}
\left(
\mathbb E\|z^T\|_{L^2(G)}^2
\right)^{1/2}.
\end{aligned}
\]
This gives the desired interpolation inequality \eqref{eq:interpolation}.
\end{proof}
%%%%%%%%%%%%%%%%%%%%%%%%%%%%%%%%%%%%%%%%%%%%%%%%%%%%%%%%%%%%%%%%%%%%%%%%%%%%%%
\subsection{Observability Inequality}
%%%%%%%%%%%%%%%%%%%%%%%%%%%%%%%%%%%%%%%%%%%%%%%%%%%%%%%%%%%%%%%%%%%%%%%%%%%%%%

The interpolation inequality \eqref{eq:interpolation} provides a local estimate
relating the energy of the adjoint solution to its observation on the control
region. We now extend this estimate by means of the Lebeau--Robbiano
telescoping argument. The resulting estimate is formulated at an arbitrary
intermediate time $s\in[0,T)$ and will be the main tool for proving the
observability inequality and the unique continuation property of the adjoint
equation. Here, we assume that the time-measurable set $E_T\subset(0,T)$ satisfies the
following stronger measurability condition:
\begin{equation}
\label{eq:strong-measurability}
|(s,T)\cap E_T|>0,
\qquad
\text{for every }s\in[0,T).
\end{equation}
The observation is performed on the space-time set
\[
((s,T)\cap E_T)\times\omega.
\]

We next establish the main observability inequality.

\begin{thm}[Observability inequality]
\label{thm:observability}

Assume that $\omega\subset G$ satisfies the $(\gamma,\rho)$-sampling
condition and that $E_T$ satisfies \eqref{eq:strong-measurability}. Then there
exists a constant $C_{T,s,E_T}>0$, depending only on $T$, $s$, the measure of
$(s,T)\cap E_T$, the geometry of the metric tree, the sampling parameters
$(\gamma,\rho)$, and the bounds of the coefficients $a_e$ and $b_e$, such that the solution $(z,Z)$ of the adjoint stochastic equation
\eqref{eq:state-systemadjoint} satisfies for every $s\in[0,T)$,
\begin{equation}
\label{eq:general-observability}
\mathbb E
\|z(s)\|_{L^2(G)}^2
\leq
C_{T,s,E_T}
\mathbb E
\int_s^T
\chi_{E_T}(t)
\|z(t)\|_{L^2(\omega)}^2\,dt .
\end{equation}

\end{thm}

\begin{proof}
The proof is based on Proposition~\ref{prop:interpolation} and the classical
Lebeau--Robbiano telescoping procedure. Since
\eqref{eq:strong-measurability} holds, the Lebesgue density theorem
(\cite{Lionsopt71}) yields a density point
\[
\tau\in E_T\cap(s,T).
\]
We may choose $\theta\in(0,1)$ and an increasing sequence
$(s_i)_{i\geq0}$ such that
\[
s<s_0<s_1<\cdots<s_i<s_{i+1}<\cdots<\tau,
\qquad
s_i\uparrow\tau,
\]
and
\begin{equation}
\label{eq:interval-sequence}
\tau-s_{i+1}
=
\theta(\tau-s_i),
\qquad i\geq0.
\end{equation}
In particular,
\[
s_{i+1}-s_i
=
(1-\theta)(\tau-s_i),
\]
and hence
\[
s_{i+1}-s_i\longrightarrow0.
\]
Since $\tau$ is a density point of $E_T$, by choosing $s_0$ sufficiently
close to $\tau$, there exists a constant $c_0>0$ such that
\begin{equation}
\label{eq:density-property}
|E_T\cap(s_i,s_{i+1})|
\geq
c_0(s_{i+1}-s_i),
\qquad i\geq0.
\end{equation}
For convenience, set
\[
\Lambda_i
=
\left(
\mathbb E
\|z(s_i)\|_{L^2(G)}^2
\right)^{1/2}.
\]
For $t\in(s_i,s_{i+1})$, Proposition~\ref{prop:interpolation}, with
$T$ replaced by $s_{i+1}$, gives
\[
\begin{aligned}
\mathbb E
\|z(s_i)\|_{L^2(G)}^2
\leq{}&
C
\exp\left(
\frac{C}{s_{i+1}-s_i}
\right)
\left(
\mathbb E
\|z(t)\|_{L^2(\omega)}^2
\right)^{1/2}
\left(
\mathbb E
\|z(s_{i+1})\|_{L^2(G)}^2
\right)^{1/2}.
\end{aligned}
\]
Thus,
\begin{equation}
\label{eq:interpolation-sequence}
\Lambda_i^2
\leq
C
\exp\left(
\frac{C}{s_{i+1}-s_i}
\right)
\left(
\mathbb E
\|z(t)\|_{L^2(\omega)}^2
\right)^{1/2}
\Lambda_{i+1}.
\end{equation}
Integrating \eqref{eq:interpolation-sequence} over
$E_T\cap(s_i,s_{i+1})$ and using \eqref{eq:density-property}, we obtain
\[
\Lambda_i^2
\leq
\frac{C}{s_{i+1}-s_i}
\exp\left(
\frac{C}{s_{i+1}-s_i}
\right)
\Lambda_{i+1}
\int_{E_T\cap(s_i,s_{i+1})}
\left(
\mathbb E
\|z(t)\|_{L^2(\omega)}^2
\right)^{1/2}dt.
\]
Consequently,
\begin{equation}
\label{eq:sqrt-interpolation}
\Lambda_i
\leq
C(s_{i+1}-s_i)^{-1/2}
\exp\left(
\frac{C}{2(s_{i+1}-s_i)}
\right)
\left(
\Lambda_{i+1}
\int_{E_T\cap(s_i,s_{i+1})}
\left(
\mathbb E
\|z(t)\|_{L^2(\omega)}^2
\right)^{1/2}dt
\right)^{1/2}.
\end{equation}
By Young's inequality, for every $\varepsilon_i>0$,
\begin{equation}
\label{eq:young-step}
\Lambda_i
\leq
\varepsilon_i\Lambda_{i+1}
+
C\varepsilon_i^{-1}
(s_{i+1}-s_i)^{-1}
\exp\left(
\frac{C}{s_{i+1}-s_i}
\right)
\int_{E_T\cap(s_i,s_{i+1})}
\left(
\mathbb E
\|z(t)\|_{L^2(\omega)}^2
\right)^{1/2}dt.
\end{equation}
Set $h_i=s_{i+1}-s_i$. By \eqref{eq:interval-sequence}, we have $h_{i+1}=\theta h_i$. Choose
constants $K>0$ and $a>0$ such that
\[
K\geq a\left(\frac1\theta-1\right)
\qquad\text{and}\qquad
a>C+K,
\]
and set
\[
\varepsilon_i=\exp\left(-\frac{K}{h_i}\right),
\qquad
\Theta_i=\exp\left(-\frac{a}{h_i}\right).
\]
Multiplying \eqref{eq:young-step} by $\Theta_i$ gives
\[
\Theta_i\Lambda_i
\leq
\Theta_i\varepsilon_i\Lambda_{i+1}
+
C\Theta_i\varepsilon_i^{-1}h_i^{-1}
\exp\left(\frac{C}{h_i}\right)
\int_{E_T\cap(s_i,s_{i+1})}
\left(
\mathbb E
\|z(t)\|_{L^2(\omega)}^2
\right)^{1/2}dt.
\]
The choice of $K$ implies
\[
\Theta_i\varepsilon_i\leq\Theta_{i+1}.
\]
Moreover, since $a>C+K$, setting $\delta=a-C-K>0$, we have
\[
\Theta_i\varepsilon_i^{-1}h_i^{-1}
\exp\left(\frac{C}{h_i}\right)
=
\frac{1}{h_i}\exp\left(-\frac{\delta}{h_i}\right)
\leq
\frac{1}{e\delta}
=:C_0,
\]
where $C_0>0$ is independent of $i$. Thus, after redefining the generic
constant $C$,
\[
\Theta_i\varepsilon_i^{-1}h_i^{-1}
\exp\left(\frac{C}{h_i}\right)
\leq C.
\]
Therefore,
\begin{equation}
\label{eq:weighted-telescoping}
\Theta_i\Lambda_i
\leq
\Theta_{i+1}\Lambda_{i+1}
+
C
\int_{E_T\cap(s_i,s_{i+1})}
\left(
\mathbb E
\|z(t)\|_{L^2(\omega)}^2
\right)^{1/2}dt.
\end{equation}
Summing \eqref{eq:weighted-telescoping} from $i=0$ to $N$ yields
\begin{align}
\label{ineqqforoi}
\Theta_0\Lambda_0
\leq
\Theta_{N+1}\Lambda_{N+1}
+
C
\int_{E_T\cap(s_0,s_{N+1})}
\left(
\mathbb E
\|z(t)\|_{L^2(\omega)}^2
\right)^{1/2}dt.
\end{align}
The energy estimate for the adjoint equation gives
\[
\Lambda_i
\leq
C_T
\left(
\mathbb E\|z^T\|_{L^2(G)}^2
\right)^{1/2},
\qquad i\geq0.
\]
Since $s_i\uparrow\tau$, we have $h_i\to0$ and hence
\[
\Theta_i=\exp\left(-\frac{a}{h_i}\right)\longrightarrow0.
\]
It follows that
\[
\Theta_{N+1}\Lambda_{N+1}\longrightarrow0
\qquad\text{as }N\to\infty.
\]
Consequently, \eqref{ineqqforoi} implies
\begin{align}
\label{ineqq1}
\Lambda_0
\leq
C
\int_{E_T\cap(s_0,\tau)}
\left(
\mathbb E
\|z(t)\|_{L^2(\omega)}^2
\right)^{1/2}dt.
\end{align}
It remains to estimate $\Lambda(s)$ in terms of $\Lambda_0$. By the energy
estimate, since $s<s_0$, we have
\[
\left(
\mathbb E\|z(s)\|_{L^2(G)}^2
\right)^{1/2}
\leq
C
\left(
\mathbb E\|z(s_0)\|_{L^2(G)}^2
\right)^{1/2}.
\]
Therefore, by the definition of $\Lambda_0$,
\begin{align}
\label{ineqq12}
\left(
\mathbb E\|z(s)\|_{L^2(G)}^2
\right)^{1/2}
\leq
C\Lambda_0.
\end{align}
Combining \eqref{ineqq1} and \eqref{ineqq12}, we obtain
\[
\left(
\mathbb E
\|z(s)\|_{L^2(G)}^2
\right)^{1/2}
\leq
C
\int_s^T
\chi_{E_T}(t)
\left(
\mathbb E
\|z(t)\|_{L^2(\omega)}^2
\right)^{1/2}dt.
\]
Finally, by the Cauchy--Schwarz inequality,
\[
\begin{aligned}
&
\left(
\int_s^T
\chi_{E_T}(t)
\left(
\mathbb E
\|z(t)\|_{L^2(\omega)}^2
\right)^{1/2}dt
\right)^2
\\
&\qquad\leq
|(s,T)\cap E_T|
\int_s^T
\chi_{E_T}(t)
\mathbb E
\|z(t)\|_{L^2(\omega)}^2\,dt.
\end{aligned}
\]
Therefore,
\[
\mathbb E
\|z(s)\|_{L^2(G)}^2
\leq
C_{T,s,E_T}
\mathbb E
\int_s^T
\chi_{E_T}(t)
\|z(t)\|_{L^2(\omega)}^2\,dt.
\]
This proves the observability inequality \eqref{eq:general-observability}.
\end{proof}

From the observability inequality \eqref{eq:general-observability}, we
immediately deduce the following consequences.

\begin{cor}[Standard observability inequality]
\label{cor:obserineqsta}
Let \(s=0\) in \eqref{eq:strong-measurability} and assume that \(\omega\subset G\) satisfies the
\((\gamma,\rho)\)-sampling condition. Then there exists a constant
$C_{T,E_T}>0$, depending only on \(T\), the measure of \(E_T\), the geometry
of the metric tree, the sampling parameters \((\gamma,\rho)\), and the
bounds on the coefficients \(a_e\) and $b_e$, such that the solution $(z,Z)$ of the
adjoint stochastic equation \eqref{eq:state-systemadjoint} satisfies
\begin{equation}
\label{eq:standard-observability}
\mathbb{E}\|z(0)\|_{L^2(G)}^2
\leq
C_{T,E_T}
\mathbb{E}\int_0^T
\chi_{E_T}(t)
\|z(t)\|_{L^2(\omega)}^2\,dt.
\end{equation}
\end{cor}

\begin{cor}[Unique continuation property]
\label{cor:UCP-adjoint}
Assume that $\omega\subset G$ satisfies the $(\gamma,\rho)$-sampling condition
and that \eqref{eq:strong-measurability} holds for the measurable time set
$E_T$. Let $(z,Z)$ be the solution of the adjoint stochastic equation
\eqref{eq:state-systemadjoint}. If
\[
z=0
\quad\textnormal{on } E_T\times\omega,
\]
then
\[
z(s)=0
\quad\textnormal{in } L^2(G),\quad
\textnormal{for every }s\in[0,T),\quad\textnormal{a.s.},
\]
and hence, by the continuity of the adjoint solution in time,
\[
z^T=z(T)=0
\quad\textnormal{in } L^2(G),\quad\textnormal{a.s.}
\]
\end{cor}

%%%%%%%%%%%%%%%%%%%%%%%%%%%%%%%%%%%%%%%%%%%%%%%%%%%%%%%%%%%%%%%%%%%%%%%%%%%%%%
\section{Main Controllability Results} \label{sec5}

In this section, we establish the distributed null controllability of
the hybrid system \eqref{eq:state-system} by means of a duality
argument. More precisely, we use the observability inequality
\eqref{eq:standard-observability} to derive null controllability
through the Hilbert Uniqueness Method (HUM). The control is supported
on the measurable space--time set $E_T\times\omega$, where
\begin{align}\label{condionET}
E_T\subset(0,T),\qquad |E_T|>0,
\end{align}
and $\omega\subset G$ is a $(\gamma,\rho)$-sampling set.

The main null controllability result for the system \eqref{eq:state-system} is
stated as follows.

%%%%%%%%%%%%%%%%%%%%%%%%%%%%%%%%%%%%%%%%%%%%%%%%%%%%%%%%%%%%%%%%%%%%%%%%%%%%%%

\begin{thm}[Null controllability]
\label{thm:null}

Assume that \(\omega\subset G\) satisfies the \((\gamma,\rho)\)-sampling condition and that condition \eqref{condionET} holds. Then, for every initial datum
$y^0\in L^2_{\mathcal F_0}(\Omega;L^2(G))$, there exists a control
$u\in L^2_{\mathcal F}(0,T;L^2(\omega))$ such that the solution of the
controlled hybrid stochastic--deterministic heat equation
\eqref{eq:state-system} satisfies
\[
y(T)=0
\quad\textnormal{in }G,\quad \textnormal{a.s.}
\]
Moreover, the control can be chosen so that
\begin{equation}
\label{eq:control-estimate-new}
\mathbb E
\int_0^T
\chi_{E_T}(t)
\|u(t)\|_{L^2(\omega)}^2\,dt
\leq
C_{T,E_T}
\mathbb E
\|y^0\|_{L^2(G)}^2,
\end{equation}
where $C_{T,E_T}>0$ is the observability constant in
\eqref{eq:standard-observability}.
\end{thm}

\begin{proof}
Let $y^0\in L^2_{\mathcal F_0}(\Omega;L^2(G))$ be arbitrary. For
$\varepsilon>0$, we consider the following regularized optimal control
problem:
\begin{equation}
\label{eq:regularized-control-problem}
\inf_{u\in L^2_{\mathcal F}(0,T;L^2(\omega))}
J_\varepsilon(u),
\end{equation}
where
\begin{equation}
\label{eq:regularized-control-functional}
J_\varepsilon(u)
=
\frac12
\mathbb E\int_0^T
\|u(t)\|_{L^2(\omega)}^2\,dt
+
\frac{1}{2\varepsilon}
\mathbb E\|y(T)\|_{L^2(G)}^2,
\end{equation}
and $y$ denotes the solution of the forward system
\eqref{eq:state-system} corresponding to the initial datum $y^0$ and
the control $u$. The control acts on the time set $E_T$ through
\[
B_{E_T}(t)u
=
\chi_{E_T}(t)\chi_\omega u.
\]

The functional $J_\varepsilon$ is well-defined, continuous, strictly
convex, and coercive on
$L^2_{\mathcal F}(0,T;L^2(\omega))$. Hence, the problem \eqref{eq:regularized-control-problem} admits a unique
minimizer
\[
u_\varepsilon
\in
L^2_{\mathcal F}(0,T;L^2(\omega)),
\]
and we denote by $y_\varepsilon$ the corresponding solution of
\eqref{eq:state-system}.

By the first-order optimality condition and the duality relation between
the forward system \eqref{eq:state-system} and the adjoint system
\eqref{eq:state-systemadjoint}, the optimal control is characterized by
\begin{equation}
\label{eq:optimal-control-characterization}
u_\varepsilon
=
-B_{E_T}^*z_\varepsilon
=
-\chi_{E_T}(t)z_\varepsilon|_\omega,
\end{equation}
where $(z_\varepsilon,Z_\varepsilon)$ is the solution of the adjoint
system \eqref{eq:state-systemadjoint} with the terminal condition
\begin{equation}
\label{eq:adjoint-terminal-condition}
z_\varepsilon(T)
=
\frac{1}{\varepsilon}y_\varepsilon(T).
\end{equation}

Applying the duality relation \eqref{dualrelation} to
$y_\varepsilon$ and $z_\varepsilon$, we obtain
\[
\begin{aligned}
\mathbb E
(y_\varepsilon(T),z_\varepsilon(T))_{L^2(G)}
-
\mathbb E
(y^0,z_\varepsilon(0))_{L^2(G)}
=
\mathbb E\int_0^T
\left(
u_\varepsilon(t),
B_{E_T}^*(t)z_\varepsilon(t)
\right)_{L^2(\omega)}
\,dt.
\end{aligned}
\]
Using \eqref{eq:optimal-control-characterization} and
\eqref{eq:adjoint-terminal-condition}, it follows that
\[
\begin{aligned}
\frac{1}{\varepsilon}
\mathbb E\|y_\varepsilon(T)\|_{L^2(G)}^2
+
\mathbb E\int_0^T
\|u_\varepsilon(t)\|_{L^2(\omega)}^2\,dt
=
\mathbb E
(y^0,z_\varepsilon(0))_{L^2(G)}.
\end{aligned}
\]
Consequently, by the Cauchy--Schwarz inequality,
\begin{equation}
\label{eq:energy-estimate}
\begin{aligned}
\mathbb E\int_0^T
\|u_\varepsilon(t)\|_{L^2(\omega)}^2\,dt
+
\frac{1}{\varepsilon}
\mathbb E\|y_\varepsilon(T)\|_{L^2(G)}^2
\leq&
\left(
\mathbb E\|y^0\|_{L^2(G)}^2
\right)^{1/2}
\\
&\times
\left(
\mathbb E\|z_\varepsilon(0)\|_{L^2(G)}^2
\right)^{1/2}.
\end{aligned}
\end{equation}
On the other hand, by the observability inequality \eqref{eq:standard-observability} and the
optimality characterization \eqref{eq:optimal-control-characterization},
we have
\[
\mathbb E\|z_\varepsilon(0)\|_{L^2(G)}^2
\leq
C_{T,E_T}
\mathbb E\int_0^T
\|u_\varepsilon(t)\|_{L^2(\omega)}^2\,dt.
\]
Substituting this estimate into \eqref{eq:energy-estimate}, we obtain
\[
\begin{aligned}
\mathbb E\int_0^T
\|u_\varepsilon(t)\|_{L^2(\omega)}^2\,dt
+
\frac{1}{\varepsilon}
\mathbb E\|y_\varepsilon(T)\|_{L^2(G)}^2
\leq&\,
C_{T,E_T}^{1/2}
\left(
\mathbb E\|y^0\|_{L^2(G)}^2
\right)^{1/2}
\\
&\times
\left(
\mathbb E\int_0^T
\|u_\varepsilon(t)\|_{L^2(\omega)}^2\,dt
\right)^{1/2}.
\end{aligned}
\]
Applying Young's inequality, we obtain
\begin{equation}
\label{eq:uniform-estimate-both}
\mathbb E\int_0^T
\|u_\varepsilon(t)\|_{L^2(\omega)}^2\,dt
+
\frac{2}{\varepsilon}
\mathbb E\|y_\varepsilon(T)\|_{L^2(G)}^2
\leq
C_{T,E_T}
\mathbb E\|y^0\|_{L^2(G)}^2,
\end{equation}
where $C_{T,E_T}$ is independent of $\varepsilon$.

Since $u_\varepsilon$ vanishes almost everywhere on
$(0,T)\setminus E_T$, we have
\begin{equation}
\label{eq:uniform-control-estimate}
\mathbb E\int_0^T
\chi_{E_T}(t)
\|u_\varepsilon(t)\|_{L^2(\omega)}^2\,dt
\leq
C_{T,E_T}
\mathbb E\|y^0\|_{L^2(G)}^2.
\end{equation}
Moreover, \eqref{eq:uniform-estimate-both} gives
\begin{equation}
\label{eq:terminal-estimate}
\mathbb E\|y_\varepsilon(T)\|_{L^2(G)}^2
\leq
\frac{C_{T,E_T}}{2}\,
\varepsilon
\mathbb E\|y^0\|_{L^2(G)}^2.
\end{equation}
Consequently,
\begin{equation}
\label{eq:terminal-convergence-new}
y_\varepsilon(T)
\longrightarrow0
\quad\text{strongly in }
L^2_{\mathcal F_T}(\Omega;L^2(G))
\quad\text{as }\varepsilon\to0.
\end{equation}

The estimate \eqref{eq:uniform-control-estimate} shows that
$\{u_\varepsilon\}_{\varepsilon>0}$ is bounded in
$L^2_{\mathcal F}(0,T;L^2(\omega))$. Hence, there exist a sequence
$\varepsilon_n\to0$, a subsequence, still denoted by
$\varepsilon_n$, and a control
\[
u\in L^2_{\mathcal F}(0,T;L^2(\omega))
\]
such that
\begin{equation}
\label{eq:weak-convergence-control}
u_{\varepsilon_n}
\rightharpoonup u
\quad\text{weakly in }
L^2_{\mathcal F}(0,T;L^2(\omega)).
\end{equation}

Let $y$ be the solution of the forward system
\eqref{eq:state-system} corresponding to the initial datum $y^0$ and the
control $u$. By the linearity and continuity of the solution operator
with respect to the control, \eqref{eq:weak-convergence-control} implies
\[
y_{\varepsilon_n}(T)
\rightharpoonup
y(T)
\quad\text{weakly in }
L^2_{\mathcal F_T}(\Omega;L^2(G)).
\]
On the other hand, \eqref{eq:terminal-convergence-new} gives
\[
y_{\varepsilon_n}(T)
\longrightarrow0
\quad\text{strongly in }
L^2_{\mathcal F_T}(\Omega;L^2(G)).
\]
Therefore,
\[
y(T)=0
\quad\text{in }
L^2_{\mathcal F_T}(\Omega;L^2(G)).
\]

Finally, by the weak lower semicontinuity of the norm and
\eqref{eq:uniform-control-estimate}, we have that
\[
\begin{aligned}
\mathbb E\int_0^T
\chi_{E_T}(t)
\|u(t)\|_{L^2(\omega)}^2\,dt
&\leq
\liminf_{n\to\infty}
\mathbb E\int_0^T
\chi_{E_T}(t)
\|u_{\varepsilon_n}(t)\|_{L^2(\omega)}^2\,dt
\\
&\leq
C_{T,E_T}
\mathbb E\|y^0\|_{L^2(G)}^2.
\end{aligned}
\]
Thus, the control $u$ drives the solution to zero at time $T$ and
satisfies the estimate \eqref{eq:control-estimate-new}. This completes
the proof of Theorem \ref{thm:null}.
\end{proof}

%%%%%%%%%%%%%%%%%%%%%%%%%%%%%%%%%%%%%%%%%%%%%%%%%%%%%%%%%%%%%%%%%%%%%%%%%%%%%%

For completeness, in the remainder of this section, we show that the unique
continuation property in Corollary~\ref{cor:UCP-adjoint} implies the
approximate controllability of the hybrid stochastic--deterministic heat
equation \eqref{eq:state-system}. We first introduce the reachable set
associated with the control time-space region $E_T\times\omega$.

Let $y^0\in L^2_{\mathcal F_0}(\Omega;L^2(G))$ and let
$u\in L^2_{\mathcal F}(0,T;L^2(\omega))$ be an admissible control. We denote
by $y(T;y^0,u)$ the terminal state of  \eqref{eq:state-system} associated
with the initial condition $y^0$ and the control $u$.

The reachable set at time $T$ is defined by
\[
\mathcal R(T,y^0)
=
\left\{
y(T;y^0,u):
u\in L^2_{\mathcal F}(0,T;L^2(\omega))
\right\}.
\]

\begin{prop}[Approximate controllability]
\label{thm:approximate-controllability}

Assume that the observation set $\omega\subset G$ satisfies the
$(\gamma,\rho)$-sampling condition and that the condition \eqref{eq:strong-measurability}
holds. Then the hybrid stochastic--deterministic heat equation is
approximately controllable at time $T$. More precisely, for every initial
state $y^0\in L^2_{\mathcal F_0}(\Omega;L^2(G))$, every target state
$y^T\in L^2_{\mathcal F_T}(\Omega;L^2(G))$, and every $\varepsilon>0$, there
exists a control
\[
u_\varepsilon\in L^2_{\mathcal F}(0,T;L^2(\omega))
\]
with
$\operatorname{supp}u_\varepsilon\subset E_T\times\omega$ such that the corresponding solution of \eqref{eq:state-system} satisfies
\[
\mathbb E
\left\|
y(T;y^0,u_\varepsilon)-y^T
\right\|_{L^2(G)}^2
<
\varepsilon.
\]

\end{prop}

\begin{proof}

We use the standard duality argument between approximate controllability of
the forward system \eqref{eq:state-system} and the unique continuation
property in Corollary~\ref{cor:UCP-adjoint} for the adjoint backward system
\eqref{eq:state-systemadjoint}. Let
\[
\mathcal A:
L^2_{\mathcal F}(0,T;L^2(\omega))
\longrightarrow
L^2_{\mathcal F_T}(\Omega;L^2(G))
\]
be the control-to-state operator defined by
\[
\mathcal A u
=
y(T;0,u).
\]

It is not difficult to see that the system is approximately controllable at time $T$
if and only if
\[
\overline{\operatorname{Ran}(\mathcal A)}=\overline{\mathcal{R}(T,0)}
=
L^2_{\mathcal F_T}(\Omega;L^2(G)).
\]
By the Hilbert space duality theorem, this is equivalent to
\[
\operatorname{Ker}(\mathcal A^*)=\{0\}.
\]

Let $z^T\in\operatorname{Ker}(\mathcal A^*)$, and let $(z,Z)$ be the solution of the adjoint system
\eqref{eq:state-systemadjoint} with terminal value $z^T$. The duality
relation \eqref{dualrelation} gives
\[
(\mathcal A u,z^T)_{L^2_{\mathcal F_T}(\Omega;L^2(G))}
=
\mathbb E\int_0^T
\left(
u(t),B_{E_T}^*(t)z(t)
\right)_{L^2(\omega)}
\,dt
=
0
\]
for every admissible control $u$. Hence,
\[
B_{E_T}^*(t)z(t)=0
\]
for almost every $t\in(0,T)$, almost surely. Equivalently,
\[
z=0
\qquad\textnormal{on }E_T\times\omega.
\]
Since the condition \eqref{eq:strong-measurability} holds, the unique continuation property in
Corollary~\ref{cor:UCP-adjoint} implies that
\[
z^T=z(T)=0.
\]
Consequently,
\[
\operatorname{Ker}(\mathcal A^*)=\{0\}.
\]
Therefore,
\[
\overline{\operatorname{Ran}(\mathcal A)}
=
L^2_{\mathcal F_T}(\Omega;L^2(G)),
\]
which proves the approximate controllability of
\eqref{eq:state-system} at time $T$.
\end{proof}

%----------------------------------
\section{Conclusion and Perspectives}\label{secc55}

In this work, we have investigated the null and approximate controllability of a hybrid
 heat equation on a finite connected metric tree, with
Kirchhoff transmission conditions and localized stochastic effects. We
first established the well-posedness of the forward system and its
adjoint backward system, and developed the spectral framework associated
with the mixed Dirichlet--Neumann Kirchhoff Laplacian.

Our controllability analysis relies on a Logvinenko--Sereda-type spectral
inequality for measurable $(\gamma,\rho)$-sampling sets. By combining
this inequality with the Lebeau--Robbiano method and a telescoping
argument over measurable time sets $E_T\subset(0,T)$ of positive
Lebesgue measure, we derived an observability inequality for the adjoint
system. The duality method then yielded null controllability with
controls supported in the measurable space--time  region
$E_T\times\omega$, together with an explicit estimate of the associated
control cost in terms of the relevant geometric and sampling parameters.
Furthermore, the same duality framework allowed us to establish
approximate controllability. These results demonstrate that measurable sampling sets provide a
suitable framework for studying controllability on metric trees and
that spectral methods based on the Lebeau--Robbiano approach can be
adapted to hybrid stochastic--deterministic systems with localized
stochastic effects. They also highlight the role of the network
geometry, the transmission conditions, and the observation region in
the controllability analysis.

Several questions remain open for future research. Natural directions include extending the present results to more general metric graphs, particularly infinite metric graphs and trees with unbounded edges. In this context, an interesting direction would be to investigate the controllability of Ornstein--Uhlenbeck equations on metric trees with infinite edges, rather than considering the classical heat equation. Related studies of Ornstein--Uhlenbeck semigroups on certain graph geometries can be found in \cite{aroraFijMugrhan,Mugnorhandi}. Other possible extensions include considering spatially varying coefficients and more general stochastic perturbations, as well as investigating the effects of different transmission and boundary conditions. Further interesting problems involve the study of nonlinear extensions of the model and boundary controllability, where controls act at selected vertices or boundary edges. These extensions may require new analytical tools to address the interplay between network geometry, stochastic effects, and controllability.

\end{document}